\documentclass[12pt]{elsarticle}
\usepackage{amsmath,amssymb,amsthm,mathtools}
\usepackage{enumitem}
\usepackage{microtype}
\usepackage{longtable}
\usepackage[hidelinks]{hyperref}

\newtheorem{theorem}{Theorem}[section]
\newtheorem{proposition}[theorem]{Proposition}
\newtheorem{lemma}[theorem]{Lemma}
\newtheorem{corollary}[theorem]{Corollary}
\theoremstyle{definition}

\newtheorem{example}[theorem]{Example}
\newtheorem{hypothesis}[theorem]{Hypothesis}
\newtheorem{openproblem}[theorem]{Open Problem}
\theoremstyle{remark}
\newtheorem{remark}[theorem]{Remark}

\newcommand{\D}{\mathbb D}
\newcommand{\T}{\mathbb T}
\newcommand{\R}{\mathbb R}
\newcommand{\cD}{\mathcal D}
\newcommand{\cR}{\mathcal R}
\newcommand{\cM}{\mathcal M}
\newcommand{\cP}{\mathcal P}
\newcommand{\cE}{\mathcal E}
\newcommand{\cT}{\mathcal T}
\newcommand{\ddbar}{\bar\partial}
\newcommand{\cj}[1]{\overline{#1}}
\newcommand{\sech}{\operatorname{sech}}
\newcommand{\gen}{\operatorname{gen}}
\newcommand{\supp}{\operatorname{supp}}
\newcommand{\BMO}{\operatorname{BMO}}
\renewcommand{\Re}{\operatorname{Re}}
\renewcommand{\Im}{\operatorname{Im}}
\newcommand{\BMOA}{\operatorname{BMOA}}
\newcommand{\cA}{\mathcal A}

\journal{Journal of Functional Analysis}

\begin{document}

\begin{frontmatter}

\title{Phase-Preserving Projective Identities and a Sharp Carleson Threshold for the Wolff Primitive on the Bidisc}

\author[umn,uw]{Farhad Jafari\corref{cor1}}
\ead{fjafari@umn.edu}
\cortext[cor1]{Corresponding author.}
\affiliation[umn]{organization={University of Minnesota},
            city={Minneapolis},
            postcode={55455},
            state={MN},
            country={USA}}
\affiliation[uw]{organization={University of Wyoming (Professor Emeritus)},
            city={Laramie},
            postcode={82071},
            state={WY},
            country={USA}}

\begin{abstract}
Let $f_1,f_2$ be bounded holomorphic functions on the bidisc $\D^2$ with $|f_1f_2|\ge\delta>0$. For such a pair the corona problem is trivial, so the datum serves as a testing ground: the Koszul (Wolff) construction gives a bounded solution $u$ of an associated $\ddbar$-system, and we ask which Carleson-type estimates a bounded-primitive argument on the bidisc requires. We prove a sharp threshold for the critical form $\ddbar_1\ddbar_2u\cdot\mathcal Q$, where $\mathcal Q=P_2u-P_1u$ is the difference of the one-variable Cauchy projections of $u$. If $\mathcal Q$ is bounded, the form satisfies the open-set (Chang) Carleson estimate. A logarithmic weight in each variable always suffices, and an explicit logarithmic example shows that the weight can be neither removed nor weakened. The proofs use exact projective and signed divergence identities, which keep the complex phase until the two coordinate directions have interacted; open-set product-Carleson bounds for the mixed second derivatives of the projective coordinate of $f$; and a periodic weighted Journ\'e lemma with explicit constant $3$.
\end{abstract}


\end{frontmatter}

\section{Introduction}\label{sec:intro}

\subsection{The question and the main result}
In the Koszul (Wolff) approach to the corona problem, a solution of $f_1g_1+f_2g_2=1$ is written in terms of a function $u$ that solves a $\ddbar$-system, and everything depends on producing a \emph{bounded} $u$ (the construction is recalled in Subsection~\ref{sub:corona}). On the unit disc this is Wolff's proof of Carleson's corona theorem. On the bidisc the system is overdetermined, and solving one coordinate at a time loses a logarithm: the one-variable solutions differ from a bounded one by terms that are only $\BMO$ in each variable. The natural tool for recovering the logarithm is the product Carleson-measure and $H^1$--$\BMO$ theory of Chang and Fefferman. The first question is then which Carleson-type estimates such an argument actually needs, and for which data they hold.

We study this question for data with $|f_1f_2|\ge\delta>0$, where the bounded primitive $u$ is explicit. Write $\mathcal Q=P_2u-P_1u$ for the difference of the two one-variable Cauchy projections of $u$, and $C=-\ddbar_1\ddbar_2u$ for the mixed curvature. The product $C\mathcal Q$, which we call the \emph{critical form}, is the quantity whose Carleson estimate decides the matter. The main results, made precise in Subsection~\ref{sub:results}, are as follows.
\begin{itemize}
\item If $\mathcal Q$ is bounded, then $C\mathcal Q$ satisfies the open-set (Chang) Carleson estimate.
\item For every such datum the estimate holds after inserting a weight $(1+\ell_1+\ell_2)^{-2}$, with $\ell_j=\log\bigl(2/(1-|z_j|^2)\bigr)$, which is logarithmic in each variable.
\item An explicit logarithmic example shows that the estimate fails without the weight, and that the exponent $2$ of the weight cannot be lowered.
\end{itemize}
The critical estimate therefore has a sharp threshold: it holds for bounded $\mathcal Q$ and fails at logarithmic data.

\subsection{The corona problem and the Wolff construction}\label{sub:corona}
The corona problem on the bidisc asks whether the open bidisc $\D^2$ is dense in the maximal ideal space of $H^\infty(\D^2)$. By a standard argument this is equivalent to a statement about ideals: if $f_1,\dots,f_n\in H^\infty(\D^2)$ satisfy $|f_1|+\dots+|f_n|\ge\delta>0$ on $\D^2$, then the ideal generated by $f_1,\dots,f_n$ is all of $H^\infty(\D^2)$; that is, there are $g_1,\dots,g_n\in H^\infty(\D^2)$ with $f_1g_1+\dots+f_ng_n=1$. The lower bound on $|f_1|+\dots+|f_n|$ is clearly necessary. For the unit disc the statement is Carleson's corona theorem; for the bidisc it remains open. We are concerned here with two generators: given $f_1,f_2\in H^\infty(\D^2)$ with $|f_1|+|f_2|\ge\delta>0$, is the ideal $(f_1,f_2)$ equal to $H^\infty(\D^2)$, i.e.\ are there $g_1,g_2\in H^\infty(\D^2)$ with $f_1g_1+f_2g_2=1$? For two generators the standard route writes $g=(\cj{f_1},\cj{f_2})/F+u\,(f_2,-f_1)$, $F=|f_1|^2+|f_2|^2$, and asks for a bounded $u$ solving the $\ddbar$-system $\ddbar_ju=\omega_j$. On the disc this is Wolff's proof of Carleson's corona theorem \cite{Carleson1962,Garnett2007}. Here $\omega_j=\cj{D_j}/F^2$ with $D_j=f_1\partial_jf_2-f_2\partial_jf_1$. On the bidisc the system is overdetermined (compatibility holds because $\ddbar_1\omega_2=\ddbar_2\omega_1$), and the solutions obtained by solving in one coordinate at a time differ from one another, and from a bounded solution, by terms that are only $\BMO$ in each variable. Estimating the two coordinate directions separately loses a logarithm.
For the history of the corona problem and its state in one and several variables we refer to the collection \cite{DKSTW2014} and the references therein.

\subsection{The setting and the main quantities}
We assume that $f_1,f_2\in H^\infty(\D^2)$, $\|f_j\|_\infty\le1$, and $|f_1f_2|\ge\delta>0$ (this is hypothesis \eqref{eq:hyp} below). Since $f_1,f_2$ are zero-free on the simply connected domain $\D^2$, there are holomorphic functions $K,L$ on $\D^2$ with
\[
 f_1=e^{K-L/2},\qquad f_2=e^{K+L/2}\qquad(\text{see }\eqref{eq:KL}).
\]
The function $K$ carries the common scale, $f_1f_2=e^{2K}$, and $L$ carries the projective ratio, $f_2/f_1=e^{L}$; equivalently, $L$ is the affine coordinate of the point $[f_1\!:\!f_2]$ of the projective line. Only $\Re L$ is bounded, by $\log(1/\delta)$. In these coordinates the bounded primitive of Section~\ref{sec:coords} is
\[
 u=\tfrac12\,e^{-2K}\bigl(1+\tanh\Re L\bigr),
\]
its $\ddbar$-data are $\omega_j=\ddbar_ju=\rho\,\cj{L_j}$ with $\rho=\tfrac14e^{-2K}\sech^2(\Re L)$ and $L_j=\partial_jL$, and the mixed curvature is
\[
 C:=-\ddbar_1\ddbar_2u=-\rho\,\bigl[\cj{L_{12}}-\tanh(\Re L)\,\cj{L_1L_2}\bigr],\qquad L_{12}=\partial_1\partial_2L .
\]
Let $P_j$ denote the one-variable Cauchy projection in $z_j$ (the other variable frozen) and put
\[
 \begin{gathered}
 a=u-P_1u,\qquad b=u-P_2u,\qquad \mathcal Q=a-b=P_2u-P_1u,\\
 U=a+b,\qquad R=\omega_1P_1\omega_2-\omega_2P_2\omega_1 .
 \end{gathered}
\]
The product $C\mathcal Q$ is the \emph{critical form} studied in this paper. To measure it we use the dyadic tent energy: for a function $G$ on $\D^2$ and an open set $\Omega\subset\T^2$,
\[
 \cE_G(\Omega)=\sum_{q\subset\Omega}\int_{W_q}|G|^2\,w_1w_2\,dV,\qquad w_j=1-|z_j|^2,
\]
where the sum runs over the dyadic rectangles $q=I\times J$ contained in $\Omega$ and $W_q$ is the Whitney top of the Carleson box above $q$ (made precise in Section~\ref{sec:positive}). The condition $\cE_G(\Omega)\le M^2|\Omega|$ for all open $\Omega$ is the open-set (Chang) Carleson condition for the measure $|G|^2w_1w_2\,dV$.

\emph{This paper keeps the phase.} Every quantity above is a complex number with a modulus \emph{and} an argument, and the two coordinate directions interact through the argument (the pairing $L_1\cj{L_2}-L_2\cj{L_1}$ of the two derivatives of $L$ measures the angle between them). Taking absolute values early destroys this information. We therefore organize the computation so that the signed combination $\mathcal Q=P_2u-P_1u$ and the signed divergence identities are formed first, and moduli are taken only at the very end.

\subsection{The zero-free datum as a testing ground}
We work under the zero-free hypothesis $|f_1f_2|\ge\delta$. Then $(1/f_1,0)$ is already a corona solution, and the Koszul ansatz with the bounded $u$ reproduces it (Proposition~\ref{prop:trivial}). The corona problem itself is therefore not at stake, and no corona theorem is claimed. What the hypothesis provides is a setting in which the bounded primitive $u$, its $\ddbar$-data and the mixed curvature $C$ are explicit in the logarithmic coordinates $(K,L)$, so that the estimates a bounded-primitive argument needs can be isolated, proved where they hold, and tested by exact examples where they fail. What replaces $C\mathcal Q$ under the classical datum $|f_1|+|f_2|\ge\delta>0$ is open (Section~\ref{sec:open}).

\subsection{Results}\label{sub:results}
\begin{enumerate}[label=(\arabic*)]
\item \textbf{Projective calculus (Sections~\ref{sec:coords}--\ref{sec:div}).} The formulas for $u$, $\omega_j$ and $C$ above, together with the exact signed identities $R=\ddbar_1(\omega_2U)-\ddbar_2(\omega_1U)$, $\;2C\mathcal Q+R=-\ddbar_1(\omega_2\mathcal Q)-\ddbar_2(\omega_1\mathcal Q)$ and $C\mathcal Q=-\ddbar_1(\omega_2a)+\ddbar_2(\omega_1b)$.
\item \textbf{Product energy bounds (Section~\ref{sec:energy}).} Open-set tent energies $\int_{\cT(\Omega)}(|L_{12}|^2+|L_1L_2|^2)w_1w_2\le C\delta^{-4}|\Omega|$ (hence $\int_{\cT(\Omega)}|C|^2w_1w_2\le C\delta^{-6}|\Omega|$), via an exponential reduction that applies the product square function to $e^{\pm L}$; and rectangular crossed bounds for $|L_1L_2|^2$, $|K_1L_2|^2$ and the skew term.
\item \textbf{Positive theorem (Section~\ref{sec:positive}).} If $\mathcal Q\in L^\infty$ then $\cE_{C\mathcal Q}(\Omega)\le C_\delta\|\mathcal Q\|_\infty^2|\Omega|$ for every open $\Omega$; consequently the packet coefficients $\lambda_q$ of $C\mathcal Q$ obey $\sum_{q\subset\Omega}|\lambda_q|^2\le C_\delta\|\mathcal Q\|_\infty^2|\Omega|$. For \emph{every} zero-free datum, the same energy estimate holds, with constant $C\delta^{-8}$, when the integrand is weighted by $(1+\ell_1+\ell_2)^{-2}$, $\ell_j=\log(2/w_j)$.
\item \textbf{Sharpness (Section~\ref{sec:sharp}).} For $L=s\,(i\log(1-z_1)+z_2)$ with a suitable constant $K$ and $0<s\le s_0$, one has $\cE_{C\mathcal Q}(I\times\T)\ge c\,s^8|I|\log^2(1/|I|)$ for small dyadic arcs $I=[0,\ell)$, with an absolute constant $c$. So the unweighted estimate fails, and the exponent $2$ of the logarithmic weight in (3) cannot be lowered.
\item \textbf{Appendix~A: a periodic weighted Journ\'e lemma} (constant $3$), with motivation, its proof, and its role in a conditional extension.
\item \textbf{Section~\ref{sec:cond}: a conditional characterization.} If a far-field decay hypothesis (FF) and a Whitney-coherence hypothesis (LF) were established, the positive and negative results above would combine into an if-and-only-if statement. We state exactly what is proved and what each hypothesis would buy.
\end{enumerate}

\subsection{What is new and what is adapted}
\emph{Standard tools used:} Chang's open-set characterization of Carleson measures on the bidisc \cite{Chang1979} (see also \cite{Jafari1991} for Carleson measures on polydiscs), Chang--Fefferman product $H^1$--$\BMO$ theory \cite{ChangFefferman1980,ChangFefferman1982} and its description through Hankel operators and Carleson measures on the polydisc \cite{FergusonSadosky2000}, Journ\'e's covering lemma and its dyadic forms \cite{Journe1985,Journe1986,Pipher1986,CabrelliLaceyMolterPipher2006,HytMart2014}, and one-variable Cauchy--Green and Riesz-projection calculus (e.g.\ \cite{Range1986}). \emph{New here:} the systematic projective-coordinate reduction that keeps the phase through the whole computation; the signed divergence identities; the exponential reduction giving open-set bounds; and the sharp dichotomy (3)--(4). The Journ\'e lemma of Appendix~A is an adaptation of \cite[Thm.~8.1]{HytMart2014}; what is new is the periodic finite-above version with an explicit constant. We are not aware of a previous treatment of the corona $\ddbar$-problem that keeps the phase in this way.

\subsection{Notation}
Throughout, $w_j=1-|z_j|^2$, $dV=dA(z_1)dA(z_2)$, $\partial_j=\partial/\partial z_j$, and $L_j=\partial_jL$, $L_{jk}=\partial_j\partial_kL$, $K_j=\partial_jK$.
\begin{longtable}{@{}p{0.2\textwidth}p{0.55\textwidth}p{0.17\textwidth}@{}}
\hline
\textbf{Symbol} & \textbf{Meaning} & \textbf{Where}\\ \hline \endhead
$K,L,P$ & $f_{1,2}=e^{K\mp L/2}$, $P=f_1f_2=e^{2K}$, $B=1/P$ & \eqref{eq:KL}\\
$\phi,\ T$ & $\phi=\Re L$, $T=\tanh\phi$ & \eqref{eq:F}\\
$F$ & $|f_1|^2+|f_2|^2=2e^{2\Re K}\cosh\phi$ & \eqref{eq:F}\\
$D_j$ & $f_1\partial_jf_2-f_2\partial_jf_1=PL_j$ & \eqref{eq:DoverP}\\
$\omega_j,\ \rho$ & $\ddbar_ju$; $\omega_j=\rho\cj{L_j}$ & \eqref{eq:omega}\\
$u$ & bounded primitive $=\tfrac12B(1+T)$ & \eqref{eq:u}\\
$C$ & $-\ddbar_1\omega_2=-\ddbar_1\ddbar_2u$ & \eqref{eq:C}\\
$P_j$ & Cauchy projection in $z_j$ & Sec.~\ref{sec:div}\\
$a,b,\mathcal Q,U$ & $a=u-P_1u$, $b=u-P_2u$, $\mathcal Q=a-b$, $U=a+b$ & \eqref{eq:ab}\\
$R$ & $\omega_1P_1\omega_2-\omega_2P_2\omega_1$ & \eqref{eq:R}\\
$S(I),\ \cT(\Omega)$ & Carleson box; product tent & Sec.~\ref{sec:energy}\\
$W(I),\ W_q$ & Whitney top; $W_q=W(I)\times W(J)$ & Sec.~\ref{sec:positive}\\
$\cR(\Omega)$ & dyadic rectangles $\subset\Omega\subset\T^2$ & Sec.~\ref{sec:positive}\\
$\cE_G(\Omega)$ & dyadic tent energy of $G$ & \eqref{eq:energy}\\
$\lambda_q$ & packet coefficient $\langle C\mathcal Q,\Psi_q\rangle$ & Sec.~\ref{sec:positive}\\
\hline
\end{longtable}
\addtocounter{table}{-1}
\paragraph{Organization.} Section~\ref{sec:coords}: projective coordinates. Section~\ref{sec:div}: projections and signed divergence identities. Section~\ref{sec:energy}: product energies. Section~\ref{sec:positive}: the critical form and the positive theorem. Section~\ref{sec:sharp}: the sharp negative result. Section~\ref{sec:cond}: conditional characterization. Section~\ref{sec:open}: open problems. Appendix~A: the Journ\'e lemma. 

\section{Projective coordinates}\label{sec:coords}

This section sets up the logarithmic coordinates and obtains the formulas for the antisymmetric derivative, the $\ddbar$-data, the bounded primitive and the mixed curvature that are used throughout. Table~\ref{tab:dictionary} collects them.

\subsection{Logarithmic coordinates}
Assume throughout Sections~\ref{sec:coords}--\ref{sec:sharp}
\begin{equation}\label{eq:hyp}
 f=(f_1,f_2)\in H^\infty(\D^2)^2,\qquad \|f_j\|_\infty\le1,\qquad |f_1f_2|\ge\delta>0 .
\end{equation}
Then $\delta\le|f_j|\le1$ (e.g.\ $|f_1|\ge|f_1f_2|/|f_2|\ge\delta$). Since $\D^2$ is simply connected and $f_j$ are zero-free there are holomorphic $K,L$ with
\begin{equation}\label{eq:KL}
 f_1=e^{K-L/2},\qquad f_2=e^{K+L/2},\qquad P:=f_1f_2=e^{2K},\qquad \frac{f_2}{f_1}=e^{L}.
\end{equation}
Here $K$ is the \emph{common scale} and $L$ the \emph{projective coordinate}: $L$ is the affine coordinate of the point $[f_1\!:\!f_2]\in\mathbb{CP}^1$ in the chart $f_1\ne0$. Put $B=1/P=e^{-2K}$, $\phi=\Re L$, $T=\tanh\phi$. Because $|f_2/f_1|\in[\delta,\delta^{-1}]$,
\begin{equation}\label{eq:phibound}
 |\phi|\le\log(1/\delta),\qquad |B|\le\delta^{-1}.
\end{equation}
(The imaginary part of $L$ is not controlled; this is why $L$ is only in $\BMOA$ slice-wise, not in $H^\infty$.)

From \eqref{eq:KL} we have $|f_1|^2=e^{2\Re K-\phi}$ and $|f_2|^2=e^{2\Re K+\phi}$, hence
\begin{equation}\label{eq:F}
F:=|f_1|^2+|f_2|^2=e^{2\Re K}(e^{-\phi}+e^{\phi})=2e^{2\Re K}\cosh\phi .
\end{equation}

\subsection{The antisymmetric derivative sees only the projective coordinate}
The two-generator $\ddbar$-data are built from the antisymmetric derivative $D_j=f_1\partial_jf_2-f_2\partial_jf_1$.
From \eqref{eq:KL}, $\partial_jf_1=f_1(K_j-\tfrac12L_j)$ and $\partial_jf_2=f_2(K_j+\tfrac12L_j)$. Therefore
\[
D_j=f_1f_2\Big[(K_j+\tfrac12L_j)-(K_j-\tfrac12L_j)\Big]=P\,L_j .
\]
The common scale $K_j$ cancels exactly. Equivalently,
\begin{equation}\label{eq:DoverP}
 D_j/P=L_j .
\end{equation}
This is the first ``projective identity'': after dividing by the nonvanishing scale $P$, the antisymmetric derivative depends on the point $[f_1\!:\!f_2]$ only.

\subsection{Where the $\ddbar$-data come from, and the one-line solution}
We look for $g_1=\cj{f_1}/F+f_2u$, $g_2=\cj{f_2}/F-f_1u$. Then $f_1g_1+f_2g_2=1+u(f_1f_2-f_2f_1)=1$ for any $u$, and $g_j$ is holomorphic iff $\ddbar_jg_1=\ddbar_jg_2=0$ for $j=1,2$. Now $\ddbar_jF=f_1\cj{\partial_jf_1}+f_2\cj{\partial_jf_2}$, so
\[
\ddbar_j\frac{\cj{f_1}}F=\frac{\cj{\partial_jf_1}\,F-\cj{f_1}\,(f_1\cj{\partial_jf_1}+f_2\cj{\partial_jf_2})}{F^2}
=\frac{|f_2|^2\cj{\partial_jf_1}-\cj{f_1}f_2\cj{\partial_jf_2}}{F^2}=-\,f_2\,\frac{\cj{D_j}}{F^2},
\]
because $f_2\cj{(f_1\partial_jf_2-f_2\partial_jf_1)}=\cj{f_1}f_2\cj{\partial_jf_2}-|f_2|^2\cj{\partial_jf_1}$. Hence $\ddbar_jg_1=0$ iff
\begin{equation}\label{eq:omegadef}
 \ddbar_ju=\omega_j:=\frac{\cj{D_j}}{F^2}.
\end{equation}
The same computation gives $\ddbar_j(\cj{f_2}/F)=f_1\cj{D_j}/F^2$, so $\ddbar_jg_2=0$ is the same equation. The compatibility condition $\ddbar_1\omega_2=\ddbar_2\omega_1$ is what makes the system solvable.

By \eqref{eq:DoverP}, $\cj{D_j}=\cj P\,\cj{L_j}=e^{2\cj K}\cj{L_j}$, and by \eqref{eq:F}, $F^2=4e^{4\Re K}\cosh^2\phi$. Since $e^{2\cj K}/e^{4\Re K}=e^{2\cj K-2K-2\cj K}=e^{-2K}$,
\begin{equation}\label{eq:omega}
 \omega_j=\rho\,\cj{L_j},\qquad \rho:=\tfrac14\,e^{-2K}\sech^2\phi=\tfrac14B\sech^2\phi .
\end{equation}

We take $u:=\cj{f_2}/(f_1F)$. Its exponent is $(\cj K+\cj L/2)-(K-L/2)-2\Re K=-2K+\phi$ (using $\cj K-K-2\Re K=-2K$ and $\tfrac12(L+\cj L)=\phi$), so
\begin{equation}\label{eq:u}
u=\frac{e^{-2K}e^{\phi}}{2\cosh\phi}=\tfrac12e^{-2K}\bigl(1+\tanh\phi\bigr),
\qquad\text{i.e.}\qquad
u=\tfrac12B\,(1+T)
\end{equation}
because $e^\phi/(2\cosh\phi)=(1+\tanh\phi)/2$. In particular $|u|\le|B|\le\delta^{-1}$.

The formula \eqref{eq:u} can also be differentiated directly: since $B$ is holomorphic, $\ddbar_ju=\tfrac12B\,\sech^2\phi\,\ddbar_j\phi$. As $\phi=\tfrac12(L+\cj L)$ and $L$ is holomorphic, $\ddbar_j\phi=\tfrac12\cj{L_j}$. Hence $\ddbar_ju=\tfrac14B\sech^2\phi\,\cj{L_j}=\rho\,\cj{L_j}$, which agrees with \eqref{eq:omega}. The formula \eqref{eq:u} is therefore a \emph{complete} solution recipe: a holomorphic factor $B$ times a function of the single real harmonic function $\phi=\Re L$.

\begin{proposition}[The zero-free datum is trivially solvable]\label{prop:trivial}
Under \eqref{eq:hyp}, $(g_1,g_2)=(1/f_1,0)\in H^\infty(\D^2)^2$ solves $f_1g_1+f_2g_2=1$ with $\|g\|_\infty\le\delta^{-1}$, and the Koszul ansatz with the bounded $u$ of \eqref{eq:u} reproduces it: $g_1=\cj{f_1}/F+|f_2|^2/(f_1F)=1/f_1$ and $g_2=\cj{f_2}/F-\cj{f_2}/F=0$.
\end{proposition}
This is why we treat the zero-free datum as a laboratory. The interest is in the \emph{estimates} the construction would need, and in the structure of the signed quantities $\mathcal Q$ and $C$ that appear in them.

\subsection{Derivatives of $\rho$ and the mixed curvature}
For the holomorphic derivatives of $\rho$ we use $\partial_j\phi=\tfrac12L_j$ and $\partial_j\sech^2\phi=-2\sech^2\phi\tanh\phi\,\partial_j\phi=-\sech^2\phi\,T L_j$, while $\partial_jB=-2K_jB$. So
\begin{equation}\label{eq:rhodiff}
 \partial_j\rho=-\rho\,(2K_j+TL_j),\qquad
 \partial_j\omega_j=-\rho\,(2K_j+TL_j)\cj{L_j}.
\end{equation}
In the second formula $\partial_j\cj{L_j}=0$ because $L$ is holomorphic; so no second derivative $L_{jj}$ occurs, and the diagonal derivative of the data is purely first-order in $(K,L)$.

Define $C:=-\ddbar_1\omega_2$. Using $\omega_2=\rho\cj{L_2}$, $\ddbar_1\cj{L_2}=\cj{L_{12}}$ and $\ddbar_1\rho=\tfrac14B\,\ddbar_1\sech^2\phi=-\rho\,T\,\cj{L_1}$ (the same computation as for $\partial_j\rho$ with $\ddbar_1\phi=\tfrac12\cj{L_1}$),
\[
C=-(\ddbar_1\rho)\cj{L_2}-\rho\cj{L_{12}}=\rho\,T\,\cj{L_1L_2}-\rho\,\cj{L_{12}} ,
\]
that is
\begin{equation}\label{eq:C}
 C=-\tfrac14e^{-2K}\sech^2\phi\,\bigl[\cj{L_{12}}-\tanh\phi\;\cj{L_1L_2}\bigr].
\end{equation}
By symmetry $C=-\ddbar_2\omega_1$ as well, and by \eqref{eq:omegadef} $C=-\ddbar_1\ddbar_2u$.

\begin{lemma}[The common projective scalar]\label{lem:common}
Put $g=e^L=f_2/f_1$, $t=|g|^2$, $q=(1+t)^{-1}$, $\sigma=t(1+t)^{-2}$. Then
\[
 u=B(1-q),\qquad \omega_j=-B\,\ddbar_jq=B\sigma\,\cj{L_j},\qquad C=B\,\ddbar_1\ddbar_2q .
\]
\end{lemma}
\begin{proof}
$1-q=t/(1+t)=e^{2\phi}/(1+e^{2\phi})=\tfrac12(1+\tanh\phi)$, which with \eqref{eq:u} gives $u=B(1-q)$. Next $\ddbar_jt=t\cj{L_j}$, so $\ddbar_jq=-\sigma\cj{L_j}$, and $\omega_j=\ddbar_ju=-B\ddbar_jq$ since $B$ is holomorphic. Finally $C=-\ddbar_1\omega_2=B\ddbar_1\ddbar_2q$. (Note $\sigma=\tfrac14\sech^2\phi$, so $B\sigma=\rho$.)
\end{proof}

\subsection{Determinant and skew-Hermitian structure}
For the Jacobian determinant, with $\Delta=\partial_1f_1\partial_2f_2-\partial_1f_2\partial_2f_1$ and the formulas for $\partial_jf_i$ above,
\[
\frac{\Delta}{P}=(K_1-\tfrac12L_1)(K_2+\tfrac12L_2)-(K_1+\tfrac12L_1)(K_2-\tfrac12L_2)=K_1L_2-K_2L_1 .
\]

Combining \eqref{eq:rhodiff} with $\omega_j=\rho\cj{L_j}$ gives the cross-coordinate combination
\begin{equation}\label{eq:crossrho}
\omega_2\partial_1\rho-\omega_1\partial_2\rho
=-2\rho^2\bigl(K_1\cj{L_2}-K_2\cj{L_1}\bigr)-\rho^2T\,\bigl(L_1\cj{L_2}-L_2\cj{L_1}\bigr).
\end{equation}
The first bracket is a mixed holomorphic/antiholomorphic analogue of $\Delta/P$ (it is \emph{not} the conjugate of $\Delta/P$, since $K_j$ is paired with $\cj{L_k}$). The second bracket $Z:=L_1\cj{L_2}-L_2\cj{L_1}=2i\,\Im(L_1\cj{L_2})$ is skew-Hermitian: $\cj Z=-Z$.

\begin{remark}[Geometric reading of the phase]\label{rem:phase}
Write $L_j=|L_j|e^{i\theta_j}$. Then $Z=2i\,|L_1||L_2|\sin(\theta_1-\theta_2)$: it vanishes exactly when $L_1$ and $L_2$ have the same argument modulo $\pi$, i.e.\ when the gradient $(L_1,L_2)$ is a real multiple of a single complex vector. This is information about the \emph{phase difference} of the two coordinate derivatives. The triangle inequality applied early (to $\omega_j$, or to the two terms of $R$ in \eqref{eq:R} separately) replaces $Z$ by $|L_1||L_2|$ and throws away $\sin(\theta_1-\theta_2)$; the cancellation between the two coordinate directions is lost. All estimates below that reach the critical exponent are applied only after the signed combination has been formed.
\end{remark}

\begin{table}[ht]
\centering\small
\begin{tabular}{@{}lll@{}}
\hline
Object & Formula & Equation\\ \hline
Antisymmetric derivative & $D_j=P\,L_j$ & \eqref{eq:DoverP}\\
$\ddbar$-data & $\omega_j=\tfrac14e^{-2K}\sech^2\!\phi\;\cj{L_j}$ & \eqref{eq:omega}\\
Bounded primitive & $u=\tfrac12e^{-2K}(1+\tanh\phi)$ & \eqref{eq:u}\\
Mixed curvature & $C=-\rho\,[\cj{L_{12}}-T\,\cj{L_1L_2}]$ & \eqref{eq:C}\\
Jacobian & $\Delta/P=K_1L_2-K_2L_1$ & --\\
Skew term & $Z=L_1\cj{L_2}-L_2\cj{L_1}$, $\cj Z=-Z$ & \eqref{eq:crossrho}\\
Signed difference & $\mathcal Q=P_2u-P_1u$ & \eqref{eq:ab}\\
Signed divergence & $R=\ddbar_1(\omega_2U)-\ddbar_2(\omega_1U)$ & \eqref{eq:Rdiv}\\
Critical form & $C\mathcal Q=-\ddbar_1(\omega_2a)+\ddbar_2(\omega_1b)$ & \eqref{eq:CQab}\\ \hline
\end{tabular}
\caption{Summary of the main formulas.}\label{tab:dictionary}
\end{table}

\section{Projections and the signed divergence identities}\label{sec:div}

For a function $\varphi$ on $\D^2$ that is smooth up to the boundary in the variable $z_j$, let $P_j\varphi$ be the Cauchy (Riesz) projection in $z_j$ with the other variable $z_k\in\D$ frozen: $P_j\varphi(\cdot,z_k)$ is the holomorphic function whose boundary values are the Riesz projection of the boundary values of $\varphi(\cdot,z_k)$. Then $P_j$ is idempotent, $P_1P_2=P_2P_1$, $P_j$ commutes with $\ddbar_k$ for $k\ne j$, and $\ddbar_jP_j\varphi=0$. Let $T_j$ be the Cauchy--Green solution operator, normalized so that $\varphi=P_j\varphi+T_j(\ddbar_j\varphi)$.

\subsection{The four basic functions}
Define
\begin{equation}\label{eq:ab}
 a:=u-P_1u=T_1\omega_1,\qquad b:=u-P_2u=T_2\omega_2,\qquad
 \mathcal Q:=a-b=P_2u-P_1u,\qquad U:=a+b .
\end{equation}
Since $P_1u$ is holomorphic in $z_1$, $\ddbar_1a=\ddbar_1u=\omega_1$. Since $P_1$ commutes with $\ddbar_2$, $\ddbar_2P_1u=P_1\ddbar_2u=P_1\omega_2$, so $\ddbar_2a=\omega_2-P_1\omega_2$. Symmetrically $\ddbar_2b=\omega_2$ and $\ddbar_1b=\omega_1-P_2\omega_1$. Hence
\begin{align}
&\ddbar_1\mathcal Q=P_2\omega_1,\qquad \ddbar_2\mathcal Q=-P_1\omega_2,\qquad \ddbar_1\ddbar_2\mathcal Q=0,\label{eq:dbarQ}\\
&\ddbar_1U=2\omega_1-P_2\omega_1,\qquad \ddbar_2U=2\omega_2-P_1\omega_2 .\label{eq:dbarU}
\end{align}
($\ddbar_1\ddbar_2\mathcal Q=-\ddbar_1P_1\omega_2=0$.)
In words: $a$ and $b$ are the two one-coordinate corrections of the common primitive $u$; their \emph{sum} $U$ organizes a divergence, and their \emph{signed difference} $\mathcal Q$ is the quantity paired with the mixed curvature $C$. Both are kept.

Define the antisymmetric projection interaction
\begin{equation}\label{eq:R}
 R:=\omega_1P_1\omega_2-\omega_2P_2\omega_1 .
\end{equation}

\subsection{The three divergence identities}
Recall $\ddbar_1\omega_2=\ddbar_2\omega_1=-C$.
\begin{proposition}[Signed divergence identities]\label{prop:div}
\begin{align}
 R&=\ddbar_1(\omega_2U)-\ddbar_2(\omega_1U),\label{eq:Rdiv}\\
 2C\mathcal Q+R&=-\ddbar_1(\omega_2\mathcal Q)-\ddbar_2(\omega_1\mathcal Q),\label{eq:CQdiv}\\
 C\mathcal Q&=-\ddbar_1(\omega_2a)+\ddbar_2(\omega_1b).\label{eq:CQab}
\end{align}
\end{proposition}
\begin{proof}
\emph{(\ref{eq:Rdiv}).} By the product rule and $\ddbar_1\omega_2=\ddbar_2\omega_1$, the terms containing $U$ undifferentiated cancel:
\[
\ddbar_1(\omega_2U)-\ddbar_2(\omega_1U)=\omega_2\ddbar_1U-\omega_1\ddbar_2U
=\omega_2(2\omega_1-P_2\omega_1)-\omega_1(2\omega_2-P_1\omega_2)=\omega_1P_1\omega_2-\omega_2P_2\omega_1 ,
\]
using \eqref{eq:dbarU}; the $2\omega_1\omega_2$ terms cancel.

\emph{(\ref{eq:CQdiv}).} With $\ddbar_1\omega_2=\ddbar_2\omega_1=-C$ and \eqref{eq:dbarQ},
\[
-\ddbar_1(\omega_2\mathcal Q)-\ddbar_2(\omega_1\mathcal Q)=C\mathcal Q-\omega_2P_2\omega_1+C\mathcal Q+\omega_1P_1\omega_2=2C\mathcal Q+R .
\]

\emph{(\ref{eq:CQab}).} Using $\ddbar_1a=\omega_1$, $\ddbar_2b=\omega_2$,
\[
-\ddbar_1(\omega_2a)+\ddbar_2(\omega_1b)=Ca-\omega_2\omega_1-Cb+\omega_1\omega_2=C(a-b)=C\mathcal Q.\qedhere
\]
\end{proof}
\begin{remark}[Reading the identities]
The factor $2$ in \eqref{eq:CQdiv} is not a free constant: it counts the two product-rule contributions of $C$ (one from each divergence term). The three identities say that the antisymmetric interaction $R$, the critical form $C\mathcal Q$, and their combination are all \emph{exact} $\ddbar$-divergences of products of $\omega$ with a one-coordinate correction. Estimating either product $\omega_2a$ or $\omega_1b$ separately by moduli reintroduces the logarithm of $a,b$; the identities are used before any modulus.
\end{remark}

\subsection{Structure of the critical form}
\begin{proposition}[Structure]\label{prop:structure}
\begin{enumerate}[label=(\alph*)]
\item $C=-\ddbar_1\omega_2=-\ddbar_1\ddbar_2u$.
\item On boundary traces, with $P_j^\perp=I-P_j$: $P_2-P_1=P_2P_1^\perp-P_1P_2^\perp$. Hence $\mathcal Q$ is the difference of two mixed-frequency quadrant projections of $u$, and $\mathcal Q=0$ whenever $P_1u=P_2u$, in particular for constants and for $u$ holomorphic.
\item $C\mathcal Q=-(\ddbar_1\ddbar_2u)\,(P_2-P_1)u$.
\end{enumerate}
\end{proposition}
\begin{proof}
(a) $\omega_2=\ddbar_2u$. (b) $P_1,P_2$ are commuting idempotents: $P_2=P_2P_1+P_2P_1^\perp$ and $P_1=P_1P_2+P_1P_2^\perp$; subtract. (c) Combine (a) with $\mathcal Q=(P_2-P_1)u$.
\end{proof}

\begin{example}[One-coordinate data: exact cancellation]\label{ex:onecoord}
If $L=a_0(z_1)$ depends on $z_1$ only (while $K$ may depend on both variables), then $q=(1+|e^{L}|^2)^{-1}$ is independent of $z_2$, $B$ is holomorphic, so $\omega_2=-B\ddbar_2q=0$ and $C=0$ by Lemma~\ref{lem:common}. Thus $C\mathcal Q=0$. The same holds with the coordinates interchanged.
\end{example}

\begin{example}[Separated data: the curvature does not vanish]\label{ex:separated}
Let $L=a_0(z_1)+b_0(z_2)$ and $t=e^{2\Re L}$. By Lemma~\ref{lem:common}, $\ddbar_1q=-\sigma\cj{a_0'}$, $\ddbar_2q=-\sigma\cj{b_0'}$ with $\sigma=t(1+t)^{-2}$, and since $d\sigma/dt\cdot t=t(1-t)(1+t)^{-3}$,
\begin{equation}\label{eq:sepcurv}
 \ddbar_1\ddbar_2q=\frac{t(t-1)}{(1+t)^3}\,\cj{a_0'b_0'},\qquad
 C=B\,\frac{t(t-1)}{(1+t)^3}\,\cj{a_0'b_0'} .
\end{equation}
(Equivalently $C=\tfrac14B\,T\,\sech^2\phi\;\cj{a_0'b_0'}$ from \eqref{eq:C}, with $L_{12}=0$, $L_1L_2=a_0'b_0'$; the two expressions agree because $t(t-1)/(1+t)^3=\tfrac14\sech^2\phi\tanh\phi$ when $t=e^{2\phi}$.) So multiplicative separation $g=e^{a_0}e^{b_0}$ does not make $C$ vanish.
\end{example}

\subsection{The Wolff-type primitive and the logarithmic growth}\label{sec:logloss}
The one-variable Riesz projection of a bounded function is in $\BMOA$ and grows logarithmically: for $|h|\le1$ on $\T$ and $z\in\D$,
\begin{equation}\label{eq:loggrowth}
 |Ph(z)|\le\frac1{2\pi}\int_0^{2\pi}\frac{d\theta}{|1-ze^{-i\theta}|}\le c_0\bigl(1+\log\tfrac{2}{1-|z|^2}\bigr).
\end{equation}
Write $\ell_j=\log\frac{2}{w_j}$. Since $\|u\|_\infty\le\delta^{-1}$, \eqref{eq:loggrowth} gives
\begin{equation}\label{eq:Qgrowth}
 |P_ju(z)|\le c_0\delta^{-1}(1+\ell_j),\qquad |\mathcal Q(z)|\le c_0\delta^{-1}(2+\ell_1+\ell_2).
\end{equation}
This is the origin of the logarithm that separate estimates cannot avoid: in a term like $|P_1u|^2|\omega_1|^2$ the logarithm and the Carleson measure $|L_1|^2w_1\,dA_1$ live in the same variable. In a crossed term like $|P_2u|^2|\omega_1|^2$ they live in different variables and Fubini separates them. Section~\ref{sec:positive} shows precisely how much this logarithm costs, and Section~\ref{sec:sharp} that the cost is real.

\section{Product energy bounds}\label{sec:energy}

Identify $\T$ with $\R/\mathbb Z$ and measure arcs by normalized length $|I|$. For an arc $I$ put $S(I)=\{re^{i\theta}:e^{i\theta}\in I,\ 1-|I|\le r<1\}$ (for $I=\T$ this is all of $\D$). For an open $\Omega\subset\T^2$ the \emph{product tent} is
\[
 \cT(\Omega)=\bigcup\{S(I)\times S(J):\ I,J\ \text{arcs},\ I\times J\subset\Omega\}.
\]
For a positive measure $\mu$ on $\D$ let $\|\mu\|_{\rm Carl}=\sup_I\mu(S(I))/|I|$. We write $A\lesssim_\delta B$ if $A\le C(\delta)B$.

\subsection{Rectangular crossed bounds: where the phase structure pays}
\begin{lemma}[Crossed rectangular embedding]\label{lem:crossed}
Let $A,B$ be holomorphic on $\D^2$ with
\begin{equation}\label{eq:slices}
 \sup_{z_2\in\D}\sup_I\frac1{|I|}\int_{S(I)}|\partial_1A|^2w_1\,dA_1\le M_A,\qquad
 \operatorname*{ess\,sup}_{\zeta_1\in\T}\sup_J\frac1{|J|}\int_{S(J)}|\partial_2B(\zeta_1,z_2)|^2w_2\,dA_2\le M_B,
\end{equation}
(the second with radial boundary values in $z_1$). Then for all arcs $I,J$
\[
 \iint_{S(I)\times S(J)}|\partial_1A|^2|\partial_2B|^2\,w_1w_2\,dV\lesssim M_AM_B\,|I||J| .
\]
\end{lemma}
\begin{proof}
We use the localized one-variable Carleson embedding: if $\mu$ is a Carleson measure on $\D$ and $h$ analytic,
\begin{equation}\label{eq:locCE}
 \begin{gathered}
 \int_{S(I)}|h|^2d\mu\lesssim\|\mu\|_{\rm Carl}\int_{\T}|h^*(e^{i\theta})|^2P_I(\theta)\,d\theta,\\
 P_I=\frac{|I|^2}{(|I|+\mathrm{dist}(\cdot,I))^2},\quad\int_\T P_I\lesssim|I| ,
 \end{gathered}
\end{equation}
which follows by splitting $\T$ into $2I$ and the annuli $2^{m+1}I\setminus2^mI$, applying the ordinary embedding on the enlarged boxes and summing a geometric series. Fix $z_2$ and put $d\mu_{z_2}=|\partial_1A(\cdot,z_2)|^2w_1dA_1$; by the first condition in \eqref{eq:slices}, $\|\mu_{z_2}\|_{\rm Carl}\le M_A$. Apply \eqref{eq:locCE} with $h=\partial_2B(\cdot,z_2)$, multiply by $w_2$, integrate over $S(J)$ and use Tonelli:
\[
\begin{aligned}
\iint_{S(I)\times S(J)}\!\cdots\ &\lesssim M_A\int_\T P_I(\theta_1)\Big[\int_{S(J)}|\partial_2B(e^{i\theta_1},z_2)|^2w_2\,dA_2\Big]d\theta_1\\
&\le M_AM_B|J|\int_\T P_I\lesssim M_AM_B|I||J|.
\end{aligned}\qedhere
\]
\end{proof}

\begin{corollary}[Crossed estimates for $L$ and $K$]\label{cor:Lcrossed}
Under \eqref{eq:hyp}, for all arcs $I,J$,
\begin{align}
 &\iint_{S(I)\times S(J)}|L_1|^2|L_2|^2\,w_1w_2\,dV\lesssim_\delta|I||J|,\label{eq:Lcrossed}\\
 &\iint_{S(I)\times S(J)}\bigl(|K_1L_2|^2+|K_2L_1|^2\bigr)w_1w_2\,dV\lesssim_\delta|I||J|,\label{eq:KLcrossed}\\
 &\iint_{S(I)\times S(J)}|\rho|^4|Z|^2\,w_1w_2\,dV\lesssim_\delta|I||J| .\label{eq:skewcrossed}
\end{align}
\end{corollary}
\begin{proof}
Slices of $L$ (and of $K$, since $\Re K=\log|f_1f_2|/2$ is also bounded: $\delta\le e^{2\Re K}\le1$) have bounded real part, so by the derivative-square (Carleson) characterization of one-variable $\BMOA$ the first slice condition in \eqref{eq:slices} holds with $M_A\lesssim_\delta1$ uniformly in $z_2$. For the second, the slices $z_2\mapsto L(r\zeta_1,z_2)$ have real part bounded by $\log(1/\delta)$ uniformly in $r,\zeta_1$; Fatou's lemma passes to radial boundary values. Lemma~\ref{lem:crossed} with $(A,B)=(L,L)$, $(K,L)$ and $(L,K)$ gives \eqref{eq:Lcrossed}--\eqref{eq:KLcrossed}. Finally $|Z|\le2|L_1||L_2|$ and $|\rho|\le\tfrac14\delta^{-1}$ give \eqref{eq:skewcrossed}.
\end{proof}
These are the positive crossed estimates for the determinant term $K_1L_2-K_2L_1$, for the mixed term in \eqref{eq:crossrho}, and for the skew-Hermitian term $Z$: they hold at the \emph{critical} weight $w_1w_2$ with no logarithmic factor, which is exactly what is lost if the two coordinate contributions are estimated separately.

\subsection{Open-set bounds via an exponential reduction}
The rectangular estimates above do not by themselves control open sets; for those we use the Chang--Fefferman square-function theory of product $\BMO$.
\begin{hypothesis}[Input (CF): Chang--Fefferman square function]\label{hyp:CF}
There is an absolute $C_{\rm CF}$ with
\[
 \int_{\cT(\Omega)}|\partial_1\partial_2h|^2\,w_1w_2\,dV\le C_{\rm CF}\,\|h\|^2_{H^\infty(\D^2)}\,|\Omega|\qquad(h\in H^\infty(\D^2),\ \Omega\subset\T^2\ \text{open}).
\]
\end{hypothesis}
This is the Carleson-measure characterization of product $\BMO$ on the bidisc, valid for every open set and not only for rectangles \cite{Chang1979,ChangFefferman1980,ChangFefferman1982}; see also \cite{FergusonSadosky2000,Jafari1991} for the polydisc; $H^\infty(\D^2)\subset\BMO(\T^2)$. We use it as a cited theorem.

\begin{lemma}[Exponential reduction]\label{lem:exp}
Let $L$ be holomorphic on $\D^2$ with $|\Re L|\le M$, and $g=e^L$. Then $g^{\pm1}\in H^\infty$, $\|g^{\pm1}\|_\infty\le e^M$, and
\begin{equation}\label{eq:expid}
 L_{12}=\tfrac12\Big(\frac{g_{12}}{g}-g\,(g^{-1})_{12}\Big),\qquad L_1L_2=\tfrac12\Big(\frac{g_{12}}g+g\,(g^{-1})_{12}\Big),
\end{equation}
and for every open $\Omega\subset\T^2$
\begin{equation}\label{eq:expenergy}
 \int_{\cT(\Omega)}\bigl(|L_{12}|^2+|L_1L_2|^2\bigr)w_1w_2\,dV\le C\,e^{4M}\,|\Omega| .
\end{equation}
\end{lemma}
\begin{proof}
Differentiating $g=e^L$ and $g^{-1}=e^{-L}$: $g_{12}=g(L_{12}+L_1L_2)$ and $(g^{-1})_{12}=g^{-1}(L_1L_2-L_{12})$. Adding and subtracting (after multiplying the second by $g$) gives \eqref{eq:expid}. Since $|1/g|,|g|\le e^M$, we get $|L_{12}|^2+|L_1L_2|^2\le e^{2M}\bigl(|g_{12}|^2+|(g^{-1})_{12}|^2\bigr)$, and Input~(CF) for $h=g$ and $h=g^{-1}$ gives \eqref{eq:expenergy} with $\|h\|_\infty^2\le e^{2M}$.
\end{proof}
\begin{remark}
Under \eqref{eq:hyp} one may take $M=\log(1/\delta)$ since $e^L=f_2/f_1$. Neither $L$ nor $K$ is bounded; the exponential $g=e^L$ is. This is why the reduction is stated for $g^{\pm1}$ and why $B=e^{-2K}$ (itself in $H^\infty$ with $|B|\le\delta^{-1}$) is retained as a bounded factor in $C$.
\end{remark}

\begin{lemma}[Tent energy of the curvature]\label{lem:Cenergy}
Under \eqref{eq:hyp}, for every open $\Omega\subset\T^2$,
\[
 \int_{\cT(\Omega)}|C|^2w_1w_2\,dV\le C_\delta\,|\Omega|,\qquad C_\delta=C\,\delta^{-6}.
\]
\end{lemma}
\begin{proof}
By \eqref{eq:C}, $|C|\le\rho\,(|L_{12}|+|L_1L_2|)$ with $\rho\le\tfrac14\delta^{-1}$, so $|C|^2\le2\rho^2(|L_{12}|^2+|L_1L_2|^2)\le\tfrac18\delta^{-2}(|L_{12}|^2+|L_1L_2|^2)$. Apply \eqref{eq:expenergy} with $M=\log(1/\delta)$, which contributes $e^{4M}=\delta^{-4}$.
\end{proof}

\section{The critical form and the positive theorem}\label{sec:positive}

\subsection{Dyadic geometry, Whitney tops and packets}
Let $\cD=\bigcup_{n\ge0}\cD_n$ be the periodic dyadic tree on $\T=\R/\mathbb Z$, where $\cD_n$ consists of the half-open arcs $[j2^{-n},(j+1)2^{-n})$, $0\le j<2^n$, and $\cD_0=\{\T\}$. Put $\cR=\cD\times\cD$ and, for $\Omega\subset\T^2$,
\[
 \cR(\Omega)=\{q=I_q\times J_q\in\cR:\ q\subset\Omega\}.
\]
For $I\in\cD$ the \emph{Whitney top} is $W(I)=\{re^{2\pi i\theta}:\ \theta\in I,\ \tfrac12|I|<1-r\le|I|\}$, and for $q=I_q\times J_q$ we put $W_q=W(I_q)\times W(J_q)\subset S(I_q)\times S(J_q)$. Every $r\in[0,1)$ has exactly one $n\ge0$ with $2^{-n-1}<1-r\le2^{-n}$. Hence the tops $W(I)$, $I\in\cD$, are pairwise disjoint and cover $\D$; so the $W_q$, $q\in\cR$, are pairwise disjoint and cover $\D^2$; and for $I_0\in\cD$ one has $S(I_0)=\bigsqcup_{I\subset I_0}W(I)$. On $W_q$ we have $w_1w_2\asymp|I_q||J_q|$ (indeed $w_j=1-|z_j|^2\in(\tfrac12(1-r),2(1-r)]$).

\paragraph{Dyadic tent energy.} For a measurable function $G$ on $\D^2$ and $\Omega\subset\T^2$ put
\begin{equation}\label{eq:energy}
 \cE_G(\Omega):=\sum_{q\in\cR(\Omega)}\int_{W_q}|G|^2\,w_1w_2\,dV .
\end{equation}
Since the $W_q$ are disjoint and $W_q\subset S(I_q)\times S(J_q)\subset\cT(\Omega)$ for $q\subset\Omega$,
\begin{equation}\label{eq:energy-tent}
 \cE_G(\Omega)\le\int_{\cT(\Omega)}|G|^2w_1w_2\,dV ,\qquad \cE_G(I_0\times\T)=\int_{S(I_0)\times\D}|G|^2w_1w_2\,dV\quad(I_0\in\cD).
\end{equation}
The condition $\cE_G(\Omega)\le M^2|\Omega|$ for all open $\Omega$ is the open-set (Chang) Carleson condition for the measure $|G|^2w_1w_2\,dV$, in dyadic form. It is the critical condition we study, for $G=C\mathcal Q$. If it held with a rectangle $\Omega=I\times J$ replaced by arbitrary open sets only for rectangles, it would be a strictly weaker (rectangular) condition; we always test on all open sets, and the failure in Section~\ref{sec:sharp} is already a failure on rectangles $I\times\T$.

\paragraph{Packets and coefficients (convention (B)).} A \emph{packet family} is a family $(\Psi_q)_{q\in\cR}$ of measurable functions on $\D^2$ with
\begin{enumerate}[label=(B\arabic*)]
\item $\supp\Psi_q\subset W_q$ (so the supports are pairwise disjoint);
\item $\displaystyle\int_{\D^2}|\Psi_q|^2(w_1w_2)^{-1}dV\le1$.
\end{enumerate}
The canonical choice is $\Psi_q^{\rm can}=(w_1w_2)\mathbf 1_{W_q}\big/\big(\int_{W_q}w_1w_2\,dV\big)^{1/2}$, for which $\langle G,\Psi^{\rm can}_q\rangle$ is a constant times the $w_1w_2$-weighted mean of $G$ over $W_q$ (the Whitney average). General packets, including mean-zero ones, are allowed for the upper bounds below. The critical coefficients are
\[
 \lambda_q=\langle C\mathcal Q,\Psi_q\rangle=\int_{\D^2}C\mathcal Q\,\cj{\Psi_q}\,dV .
\]
\begin{proposition}[Coefficients are dominated by the tent energy]\label{prop:coeff}
For every packet family satisfying (B) and every $\Omega\subset\T^2$,
\[
 \sum_{q\in\cR(\Omega)}|\langle G,\Psi_q\rangle|^2\le\cE_G(\Omega).
\]
\end{proposition}
\begin{proof}
By Cauchy--Schwarz, (B1) and (B2),
\[
|\langle G,\Psi_q\rangle|^2\le\int_{W_q}|G|^2w_1w_2\,dV\cdot\int|\Psi_q|^2(w_1w_2)^{-1}dV\le\int_{W_q}|G|^2w_1w_2\,dV .
\]
Sum over $q\in\cR(\Omega)$.
\end{proof}
The reverse inequality is a Whitney-coherence property of $G$ and is not automatic (Section~\ref{sec:cond}).

\subsection{The positive theorem}
\begin{theorem}[Bounded $\mathcal Q$ implies the critical estimate]\label{thm:bounded}
Assume \eqref{eq:hyp} and $N:=\|\mathcal Q\|_{L^\infty(\D^2)}<\infty$. Then for every open $\Omega\subset\T^2$
\[
 \sum_{q\in\cR(\Omega)}|\lambda_q|^2\ \le\ \cE_{C\mathcal Q}(\Omega)\ \le\ C_\delta N^2\,|\Omega|,\qquad C_\delta=C\delta^{-6}.
\]
The same bound holds for every dyadic rectangle $I\times J$ in place of $\Omega$ (take open neighborhoods $\Omega_\eta\supset I\times J$ with $|\Omega_\eta|\le|I||J|+\eta$, $\eta\downarrow0$; $\cR(I\times J)\subset\cR(\Omega_\eta)$).
\end{theorem}
\begin{proof}
By \eqref{eq:energy-tent}, $|C\mathcal Q|\le N|C|$ and Lemma~\ref{lem:Cenergy},
\[
\cE_{C\mathcal Q}(\Omega)\le N^2\int_{\cT(\Omega)}|C|^2w_1w_2\,dV\le N^2C_\delta|\Omega| .
\]
The first inequality is Proposition~\ref{prop:coeff}.
\end{proof}
\begin{remark}[What the proof does and does not use]
The proof uses only Lemma~\ref{lem:Cenergy} (which rests on the exponential reduction and Input~(CF)) and the boundedness of $\mathcal Q$. It does not use the Journ\'e lemma, the packet partition, or any far-field estimate. The phase enters through the structure of $C$ in \eqref{eq:C}: there is no second derivative $L_{11}$ or $L_{22}$ in $C$, and the mixed second derivative $L_{12}$ and the product $L_1L_2$ are controlled by the \emph{product} square function applied to bounded functions $e^{\pm L}$.
\end{remark}

\begin{corollary}[A nontrivial subclass with $C\mathcal Q\not\equiv0$]\label{cor:class}
If $u$ extends to a H\"older function on $\cj\D^2$ (e.g.\ if $f_1,f_2$ are smooth up to the boundary), then $N<\infty$ and Theorem~\ref{thm:bounded} applies. In particular it applies to the affine family $K\equiv K_0$, $L_s=s(\alpha z_1+\beta z_2)$, $\alpha\beta\ne0$, $0<s\le s_0$, for which $C\not\equiv0$ and $\mathcal Q\not\equiv0$.
\end{corollary}
\begin{proof}
The Riesz projection is bounded on H\"older classes of $\T$ (Privalov), with a bound that is uniform in the frozen variable, so $P_ju$ and hence $\mathcal Q$ are bounded. For the affine family, $u_s=\tfrac12B(1+\tanh(s\,\Re(\alpha z_1+\beta z_2)))$ is real analytic on $\cj\D^2$. Moreover $C_s=\tfrac14Bs^2\,\tanh(s r)\sech^2(sr)\,\cj{\alpha\beta}$ with $r=\Re(\alpha z_1+\beta z_2)$ by \eqref{eq:C}, which is not identically zero; and, using $u_s=\tfrac B2+\tfrac{Bs}2r+O(s^3)$ together with $P_2\Re(\alpha z_1)=\Re(\alpha z_1)$, $P_2\Re(\beta z_2)=\beta z_2/2$ and the symmetric relations for $P_1$, one finds $\mathcal Q_s=\tfrac{Bs}{4}\bigl(\cj{\alpha z_1}-\cj{\beta z_2}\bigr)+O(s^3)\not\equiv0$.
\end{proof}

\subsection{A log-weighted estimate for every zero-free datum}
Recall $\ell_j=\log(2/w_j)$.
\begin{theorem}[Universal log-weighted estimate]\label{thm:logweight}
Assume \eqref{eq:hyp}. For every open $\Omega\subset\T^2$,
\[
 \sum_{q\in\cR(\Omega)}\int_{W_q}\frac{|C\mathcal Q|^2}{(1+\ell_1+\ell_2)^2}\,w_1w_2\,dV\ \le\ C\,\delta^{-8}\,|\Omega| .
\]
\end{theorem}
\begin{proof}
By \eqref{eq:Qgrowth}, $|\mathcal Q|\le c_0\delta^{-1}(2+\ell_1+\ell_2)\le2c_0\delta^{-1}(1+\ell_1+\ell_2)$, so the integrand is at most $4c_0^2\delta^{-2}|C|^2w_1w_2$. Sum over $q$, use \eqref{eq:energy-tent} and Lemma~\ref{lem:Cenergy}.
\end{proof}
\begin{remark}[The subcritical estimate with an $\alpha^{-2}$ loss]
Because $\sup_{0<w\le1}w^{\alpha}(1+\log\tfrac2w)^2\lesssim\alpha^{-2}$ for $0<\alpha\le1$, Theorem~\ref{thm:logweight} implies the (weaker) estimate $\int_{\cT(\Omega)}|C\mathcal Q|^2w_1^{1+\alpha}w_2^{1+\alpha}dV\lesssim_\delta\alpha^{-2}|\Omega|$: a positive power of the boundary distance always absorbs the logarithm, at the price $\alpha^{-2}$. Theorem~\ref{thm:logweight} identifies the exact logarithmic power, and Section~\ref{sec:sharp} shows it cannot be improved.
\end{remark}

\section{Sharpness: a logarithmic datum for which the estimate fails}\label{sec:sharp}

Theorem~\ref{thm:logweight} loses the factor $(1+\ell_1+\ell_2)^{2}$ relative to the bounded case. We show that this loss is real, with a complete proof.

\subsection{The datum}
Let $a(z)=i\log(1-z)$ (principal branch, $a(0)=0$) and $b(z)=z$. Then $a=a_R+ia_I$ with
\[
 a_R=-\arg(1-z)\in(-\tfrac\pi2,\tfrac\pi2),\qquad a_I=\log|1-z|,\qquad a'(z)=\frac{-i}{1-z}.
\]
Thus $e^{a}=(1-z)^i$ is bounded and bounded away from $0$, but has no limit at $z=1$. For $0<s\le1$ put
\begin{equation}\label{eq:logdatum}
 L=s\,\bigl(a(z_1)+z_2\bigr),\qquad K\equiv K_0:=-\tfrac12 s\Phi,\qquad \Phi:=\tfrac\pi2+1,\qquad f_{1,2}=e^{K_0\mp L/2}.
\end{equation}
Write $\phi_0=\Re a(z_1)+\Re z_2$, so $\phi=\Re L=s\phi_0$ and $|\phi_0|<\Phi<3$. Then $|f_j|\le e^{K_0+s\Phi/2}=1$ and $|f_1f_2|=e^{-s\Phi}\ge e^{-\Phi}=:\delta_0$, so \eqref{eq:hyp} holds with the \emph{fixed} $\delta_0$ for all $s\in(0,1]$. Here $B=e^{s\Phi}\in[1,e^\Phi]$.

\subsection{The statement}
For $\tau\ge0$ define the $\tau$-weighted dyadic tent energy
\[
 \cE^{(\tau)}(\Omega):=\sum_{q\in\cR(\Omega)}\int_{W_q}\frac{|C\mathcal Q|^2}{(1+\ell_1+\ell_2)^{2\tau}}\,w_1w_2\,dV,
\]
so that $\cE^{(0)}=\cE_{C\mathcal Q}$ and Theorem~\ref{thm:logweight} is the statement $\cE^{(1)}(\Omega)\le C\delta^{-8}|\Omega|$.
\begin{theorem}[Sharpness]\label{thm:sharp}
There are absolute constants $s_0\in(0,1]$, $\ell_0\in(0,\tfrac14]$ and $c>0$ such that for the datum \eqref{eq:logdatum} with $0<s\le s_0$, every $0\le\tau<1$, and every dyadic arc $I=[0,\ell)$ with $\ell=2^{-m}\le\ell_0$,
\[
 \cE^{(\tau)}(I\times\T)=\int_{S(I)\times\D}\frac{|C\mathcal Q|^2}{(1+\ell_1+\ell_2)^{2\tau}}\,w_1w_2\,dV\ \ge\ c\,s^8\,\ell\,\log^{\,2-2\tau}\tfrac1\ell .
\]
In particular ($\tau=0$) $\cE_{C\mathcal Q}(I\times\T)\ge c\,s^8|I|\log^2(1/|I|)$: the critical open-set Carleson estimate fails on rectangles, hence on open sets, for a family of data with fixed $\delta_0$; and (all $\tau<1$) the exponent $2$ in Theorem~\ref{thm:logweight} cannot be replaced by $2\tau<2$.
\end{theorem}
The constants do not depend on $\tau\in[0,1)$.

\begin{lemma}[A one-variable integral]\label{lem:oneint}
For $I=[0,\ell)$ with $\ell\le\tfrac12$ and $0\le\gamma\le2$,
\[
 \int_{S(I)}|a'|^2(1+\ell_1)^{\gamma}\,w_1\,dA_1\le c\,\ell\,\bigl(1+\log\tfrac1\ell\bigr)^{\gamma}.
\]
\end{lemma}
\begin{proof}
Write $z=re^{i\vartheta}$, $0\le\vartheta<2\pi\ell$, $w:=1-r\in(0,\ell]$. Then $r\ge\frac12$ and $|1-z|^2=w^2+2r(1-\cos\vartheta)\ge w^2+\frac{2}{\pi^2}\vartheta^2$. Also $w_1=1-r^2\le2w$ and $\ell_1=\log\frac2{w_1}\le\log\frac2w$. Hence the integral is at most $\frac{\pi^2}2\int_0^\ell\!\!\int_0^\infty\frac{2w}{w^2+\vartheta^2}\,d\vartheta\,(1+\log\tfrac2w)^\gamma dw=\frac{\pi^3}2\int_0^\ell(1+\log\tfrac2w)^\gamma dw$. Substituting $w=\ell v$ and using $(x+y)^\gamma\le x^\gamma(1+y)^\gamma$ for $x\ge1,y\ge0$ gives $\int_0^\ell(1+\log\frac2w)^\gamma dw\le\ell(1+\log\tfrac2\ell)^\gamma\int_0^1(1+\log\tfrac1v)^\gamma dv\le 3\ell(2+\log\tfrac1\ell)^\gamma$.
\end{proof}

\begin{proof}[Proof of Theorem~\ref{thm:sharp}]
Throughout $c$ denotes absolute constants, and $\gamma:=2-2\tau\in(0,2]$. Note $|a_I|=|\log|1-z_1||\le\ell_1$ (because $\frac{w_1}2\le1-|z_1|\le|1-z_1|\le2$) and so $|a|\le2+\ell_1$.

\emph{Step 1: exact formulas.} Here $L_{12}=0$, $L_1=sa'$, $L_2=s$. By \eqref{eq:C}, with $h(x)=\tanh x\,\sech^2x$,
\[
 C=\tfrac14Bs^2\,h(s\phi_0)\,\cj{a'} .
\]
Since $|h(x)|\le|x|$ for real $x$, and $|h(x)-x|\le c_h|x|^3$ with an absolute $c_h$ ($h$ is odd and real analytic with $h'(0)=1$, so $h(x)-x=x^3\cdot(\text{bounded})$ on $[-1,1]$, and $|h(x)-x|\le2|x|\le2|x|^3$ for $|x|\ge1$; numerically $c_h=4/3$), the function $C_{\rm lead}:=\tfrac14Bs^3\phi_0\cj{a'}$ satisfies
\[
 |C|\le\tfrac14Bs^3\Phi|a'|,\qquad |C-C_{\rm lead}|\le c\,Bs^5|a'| .
\]

\emph{Step 2: the signed difference.} By \eqref{eq:u}, $u=\tfrac B2+\tfrac{Bs}2\phi_0+r$ with $|r|=\tfrac B2|\tanh(s\phi_0)-s\phi_0|\le\tfrac B6s^3\Phi^3$ (because $\frac{d}{dx}(x-\tanh x)=\tanh^2x\le x^2$). The operator $P_2-P_1$ kills constants. Since $a\in H^2$ in $z_1$, $P_1a=a$ and $P_1\cj a=\cj{a(0)}=0$; so $P_1\Re a=\frac a2$, $P_2\Re a=\Re a$ (it does not depend on $z_2$), $P_2\Re z_2=\frac{z_2}2$, $P_1\Re z_2=\Re z_2$. Therefore
\[
 \mathcal Q_{\rm lead}:=(P_2-P_1)\bigl(\tfrac{Bs}2\phi_0\bigr)=\tfrac{Bs}2\bigl(\Re a-\tfrac a2+\tfrac{z_2}2-\Re z_2\bigr)=\tfrac{Bs}4\bigl(\cj a-\cj{z_2}\bigr),
\]
and $\mathcal Q-\mathcal Q_{\rm lead}=(P_2-P_1)r$. By \eqref{eq:loggrowth}, $|P_jr|\le c_0\|r\|_\infty(1+\ell_j)$, so
\[
 |\mathcal Q-\mathcal Q_{\rm lead}|\le cBs^3(2+\ell_1+\ell_2),\qquad |\mathcal Q_{\rm lead}|\le\tfrac14Bs(3+\ell_1),\qquad |\mathcal Q|\le cBs(2+\ell_1+\ell_2).
\]

\emph{Step 3: the remainder.} Write $C\mathcal Q=C_{\rm lead}\mathcal Q_{\rm lead}+\mathcal E$ with $\mathcal E=(C-C_{\rm lead})\mathcal Q+C_{\rm lead}(\mathcal Q-\mathcal Q_{\rm lead})$. Steps 1--2 give $|\mathcal E|\le cB^2s^6|a'|(2+\ell_1+\ell_2)$. Because $(2+\ell_1+\ell_2)^2(1+\ell_1+\ell_2)^{-2\tau}\le4(1+\ell_1)^\gamma(1+\ell_2)^\gamma$ and $\int_\D(1+\ell_2)^\gamma w_2\,dA_2\le c$, Lemma~\ref{lem:oneint} yields
\[
 \int_{S(I)\times\D}\frac{|\mathcal E|^2}{(1+\ell_1+\ell_2)^{2\tau}}w_1w_2\,dV\le c\,B^4s^{12}\,\ell\,\bigl(1+\log\tfrac1\ell\bigr)^{\gamma}.
\]

\emph{Step 4: the main term.} $|C_{\rm lead}\mathcal Q_{\rm lead}|^2=\frac{B^4s^8}{256}\,\phi_0^2\,|a'|^2\,|a-z_2|^2$. Restrict to the part of $S(I)\times\D$ where $z_1=1-\rho e^{i\psi}$ with $0<\rho<\rho_0:=\ell/4$ and $-\frac\pi3<\psi<0$, and $|z_2|<\frac12$ (call this region $\Gamma$). We check that $\Gamma\subset S(I)\times\D$ and that there $w_1\ge\rho/2$. For $\ell\le\frac14$: $|z_1|<1$ holds since $\rho<2\cos\psi$; $\Im z_1=-\rho\sin\psi\ge0$, so the argument $\vartheta\ge0$, and $r\sin\vartheta\le\rho\le\ell/4$ with $r\ge1-\rho\ge\frac34$ gives $\vartheta\le\frac\pi2\cdot\frac\ell3<2\pi\ell$; also $1-r\le|1-z_1|<\ell/4\le\ell$. Hence $z_1\in S(I)$. Finally $1-|z_1|^2=2\rho\cos\psi-\rho^2\ge\rho-\rho^2\ge\rho/2$.

On $\Gamma$: $|a'|^2=\rho^{-2}$, $a_I=\log\rho$, and for $\rho\le e^{-2}$ we have $|a_I|\ge2$. For $|z_2|<\frac12$ and $|a_I|\ge2$, $|a-z_2|\ge|a_I|-\frac12\ge\frac12|a_I|$; and, expanding the square and using that $\int_{|z_2|<1/2}\Re z_2\,w_2\,dA_2=0$,
\[
 \int_{|z_2|<1/2}(a_R+\Re z_2)^2w_2\,dA_2\ge\int_{|z_2|<1/2}(\Re z_2)^2(1-|z_2|^2)\,dA_2=\frac{5\pi}{384}.
\]
The weight satisfies, on $\Gamma$ (using $\ell_2\le\log\frac83<1$, $\ell_1\le\log\frac4\rho$ because $w_1\ge\rho/2$, and $\rho\le e^{-2}$), $(1+\ell_1+\ell_2)^{-2\tau}\ge(2+\log\frac4\rho)^{-2\tau}\ge(3\log\tfrac1\rho)^{-2\tau}\ge\frac19\log^{-2\tau}\tfrac1\rho$. With $dA(z_1)=\rho\,d\rho\,d\psi$ and $\rho_0=\ell/4\le e^{-2}$ (this is where $\ell\le\ell_0=\frac14$ is used),
\[
 \int_\Gamma\frac{|C_{\rm lead}\mathcal Q_{\rm lead}|^2}{(1+\ell_1+\ell_2)^{2\tau}}w_1w_2\,dV
 \ge\frac{B^4s^8}{256}\cdot\frac{5\pi}{384}\cdot\frac14\cdot\frac\pi3\cdot\frac12\cdot\frac19\int_0^{\rho_0}\log^{2-2\tau}\tfrac1\rho\,d\rho
 \ge c\,B^4s^8\,\ell\,\log^{\gamma}\tfrac4\ell ,
\]
since $\log^\gamma(1/\rho)\ge\log^\gamma(1/\rho_0)$ on $(0,\rho_0)$. Thus the main term is $\ge c_1B^4s^8\,\ell\log^\gamma(1/\ell)$.

\emph{Step 5: conclusion.} Using $|x+y|^2\ge\frac12|x|^2-|y|^2$ and $B\ge1$, for $\ell\le\ell_0$ small enough that $1+\log\frac1\ell\le2\log\frac1\ell$,
\[
 \cE^{(\tau)}(I\times\T)\ge\tfrac12c_1B^4s^8\ell\log^\gamma\tfrac1\ell-c\,B^4s^{12}\ell\log^\gamma\tfrac1\ell\ \ge\ \tfrac14c_1\,s^8\,\ell\log^{\gamma}\tfrac1\ell
\]
once $c\,s^4\le c_1/4$, i.e.\ for $s\le s_0$. The equality of $\cE^{(\tau)}(I\times\T)$ with the integral over $S(I)\times\D$ is \eqref{eq:energy-tent}.
\end{proof}

\begin{corollary}[Failure of the critical estimate; sharpness of the log weight]\label{cor:fail}
(i) There is no constant $M$ depending only on $\delta_0$ for which $\cE_{C\mathcal Q}(\Omega)\le M^2|\Omega|$ holds for all open $\Omega$ and all data with $|f_1f_2|\ge\delta_0$. The failure occurs on rectangles $I\times\T$; for open $\Omega_\eta\supset I\times\T$ with $|\Omega_\eta|\le|I|+\eta$ one has $\cE(\Omega_\eta)\ge\cE(I\times\T)$ since $\cR(I\times\T)\subset\cR(\Omega_\eta)$.\\
(ii) For the datum \eqref{eq:logdatum}, $\mathcal Q$ is unbounded: by Step 2 of the proof, along $z_1=r\uparrow1$, $z_2=0$ one has $|\mathcal Q|\ge\frac{Bs}4(|\log|1-z_1||-1)-cBs^3(2+\ell_1)\to\infty$ for small $s$; so Theorem~\ref{thm:bounded} (which needs $\mathcal Q\in L^\infty$) is exactly what fails.\\
(iii) For $\tau<1$ the weighted estimate fails for this datum, whereas for $\tau=1$ it holds for all zero-free data (Theorem~\ref{thm:logweight}). Hence $\tau=1$, i.e.\ the weight $(1+\ell_1+\ell_2)^{-2}$, is the sharp endpoint.
\end{corollary}
\begin{remark}[Dichotomy]
Combining Theorems~\ref{thm:bounded}, \ref{thm:logweight} and~\ref{thm:sharp}: the Wolff-type primitive has a Carleson threshold that is attained and sharp at the scale of $\mathcal Q$. If $\mathcal Q$ is bounded, the critical form $C\mathcal Q$ is an open-set Carleson form. If $\mathcal Q$ is allowed to grow like the logarithm of the boundary distance --- which is the generic growth permitted by \eqref{eq:Qgrowth} --- the squared growth $\log^2$ appears in the Carleson constant of $C\mathcal Q$, and appears exactly. Geometrically, the singularity of the example, $a(z_1)=i\log(1-z_1)$, lies along $\{1\}\times\D\subset\partial\D^2$, an analytic disc in the boundary of the bidisc, and the divergence of the energy over the rectangles $I\times\T$ with $I$ shrinking to $1$ is concentrated over this disc; the unit ball of $\mathbb C^2$, being strictly pseudoconvex, has no such boundary discs.
\end{remark}
\begin{remark}[What is not claimed]
Theorem~\ref{thm:sharp} is a statement about the tent energy $\cE_{C\mathcal Q}$, which dominates the packet sum by Proposition~\ref{prop:coeff}. A matching \emph{lower} bound for the packet coefficients $\sum_{q\subset I\times\T}|\lambda_q|^2$ requires a Whitney-coherence property of $C\mathcal Q$ (hypothesis (LF) in Section~\ref{sec:cond}) and is not proved here.
\end{remark}

\section{A conditional characterization}\label{sec:cond}

Sections~\ref{sec:positive}--\ref{sec:sharp} prove a one-directional theorem (bounded $\mathcal Q$ suffices) and a sharp counterexample (log growth fails). Two things are missing for an if-and-only-if statement: a way to treat data whose $\mathcal Q$ is unbounded but milder than the logarithmic example, and a lower bound passing from the tent energy to the packet coefficients. This section states, as precisely as we can, what would follow from two explicit hypotheses. Nothing in this section is used elsewhere. The notation $\cM_2(\Omega)$, $\cP(R)$, $e_1(R;\Omega)$ is that of Appendix~A.

\subsection{Two hypotheses}
\begin{hypothesis}[(LF) Whitney coherence]\label{hyp:LF}
For the fixed packet family there is $c_{\rm LF}>0$ such that, for every $q\in\cR$,
\[
 \int_{W_q}|C\mathcal Q|^2\,w_1w_2\,dV\ \le\ c_{\rm LF}^{-1}\,|\lambda_q|^2 .
\]
\end{hypothesis}
By the proof of Proposition~\ref{prop:coeff} the reverse inequality holds with constant $1$, so (LF) says that Cauchy--Schwarz is nearly saturated on every Whitney box: $C\mathcal Q$ has comparable size and nearly constant phase on $W_q$ (for the canonical packets, its weighted Whitney average has modulus comparable to its weighted $L^2$ norm). It is a property of the specific function $C\mathcal Q$ and of the packets; it is not true for arbitrary functions, and it is exactly the place where a packet family with nonzero average is needed.

\begin{hypothesis}[(FF) Far-field decay]\label{hyp:FF}
There is an explicit, $\Omega$-adapted signed localization of the coefficients, $\lambda_q=\lambda_q^{\rm loc}(\Omega)+\lambda_q^{\rm far}(\Omega)$ for $q\in\cR(\Omega)$, defined by operator expressions applied to the signed quantities of Section~\ref{sec:div} (not by an arbitrary splitting of the numbers $\lambda_q$), and constants $\varepsilon>0$, $M_{\rm far}<\infty$ such that for every open $\Omega\subset\T^2$ and every $R\in\cM_2(\Omega)$
\[
 \sum_{q\in\cP(R)}|\lambda_q^{\rm far}(\Omega)|^2\ \le\ M_{\rm far}^2\,|R|\,2^{-\varepsilon\,e_1(R;\Omega)} .
\]
\end{hypothesis}
The splitting must be explicit: with $\lambda^{\rm loc}=\lambda$, $\lambda^{\rm far}=0$ the hypothesis holds trivially and the ``local estimate'' below is the desired conclusion itself. The decay in $e_1(R;\Omega)$ cannot be replaced by a decay independent of $\Omega$ (a thin strip in the second variable makes $e_1(R;\Omega)=\gen(I_R)$ while $R$ stays $2$-maximal), which is why the Journ\'e weights of Appendix~A are needed. The bare Cauchy commutator gives no summable gain on the far annuli (each dyadic annulus of the kernel contributes $O(1)$, and the sum reproduces the $\BMOA$ logarithm of \eqref{eq:loggrowth}); decay would have to come from an additional signed cancellation, and finding it is the first open problem below.

\subsection{What follows}
\begin{theorem}[Reduction to a local estimate]\label{thm:reduction}
Assume (FF). For every open $\Omega\subset\T^2$,
\begin{align*}
 \sum_{q\in\cR(\Omega)}|\lambda_q|^2&\le2\sum_{q\in\cR(\Omega)}|\lambda_q^{\rm loc}(\Omega)|^2+\frac{6M_{\rm far}^2}{1-2^{-\varepsilon}}\,|\Omega|,\\
 \sum_{q\in\cR(\Omega)}|\lambda_q^{\rm loc}(\Omega)|^2&\le2\sum_{q\in\cR(\Omega)}|\lambda_q|^2+\frac{6M_{\rm far}^2}{1-2^{-\varepsilon}}\,|\Omega| .
\end{align*}
Consequently the open-set estimate $\sum_{q\in\cR(\Omega)}|\lambda_q|^2\le M^2|\Omega|$ for all open $\Omega$ holds if and only if the local estimate $\sum_{q\in\cR(\Omega)}|\lambda_q^{\rm loc}(\Omega)|^2\le M_{\rm loc}^2|\Omega|$ holds for all open $\Omega$, with $M^2\le2M_{\rm loc}^2+6M_{\rm far}^2/(1-2^{-\varepsilon})$ and $M_{\rm loc}^2\le2M^2+6M_{\rm far}^2/(1-2^{-\varepsilon})$.
\end{theorem}
\begin{proof}
Use $|x+y|^2\le2|x|^2+2|y|^2$ together with $\lambda=\lambda^{\rm loc}+\lambda^{\rm far}$ for the first inequality, and $\lambda^{\rm loc}=\lambda-\lambda^{\rm far}$ for the second. In both cases it remains to bound the far part. The packets $\cP(R)$, $R\in\cM_2(\Omega)$, partition $\cR(\Omega)$ (Lemma~\ref{lem:packets}), so by (FF) and Corollary~\ref{cor:journe-exp},
\[
 \sum_{q\in\cR(\Omega)}|\lambda_q^{\rm far}|^2=\sum_{R\in\cM_2(\Omega)}\sum_{q\in\cP(R)}|\lambda_q^{\rm far}|^2\le M_{\rm far}^2\sum_{R\in\cM_2(\Omega)}|R|2^{-\varepsilon e_1(R;\Omega)}\le\frac{3M_{\rm far}^2}{1-2^{-\varepsilon}}|\Omega| .\qedhere
\]
\end{proof}

\begin{theorem}[Characterization of the critical estimate under (LF)]\label{thm:LFchar}
Assume (LF). The following are equivalent:
\begin{enumerate}[label=(\roman*)]
\item there is $M$ with $\sum_{q\in\cR(\Omega)}|\lambda_q|^2\le M^2|\Omega|$ for all open $\Omega\subset\T^2$;
\item there is $M'$ with $\cE_{C\mathcal Q}(\Omega)\le M'^2|\Omega|$ for all open $\Omega\subset\T^2$.
\end{enumerate}
Moreover $M^2\le M'^2$ and $M'^2\le c_{\rm LF}^{-1}M^2$.
\end{theorem}
\begin{proof}
(ii)$\Rightarrow$(i) and $M^2\le M'^2$ is Proposition~\ref{prop:coeff}. (i)$\Rightarrow$(ii): by (LF),
\[
\cE_{C\mathcal Q}(\Omega)=\sum_{q\in\cR(\Omega)}\int_{W_q}|C\mathcal Q|^2w_1w_2\le c_{\rm LF}^{-1}\sum_{q\in\cR(\Omega)}|\lambda_q|^2 .
\]
\end{proof}

\begin{corollary}[What (FF) and (LF) would give]\label{cor:iff}
Assume (FF) and (LF). Then, for the datum in question, the following are equivalent: (i) the critical packet estimate; (ii) the critical tent-energy estimate $\cE_{C\mathcal Q}(\Omega)\lesssim|\Omega|$; (iii) the local estimate of Theorem~\ref{thm:reduction}. In particular:
\begin{itemize}[leftmargin=*]
\item if $\mathcal Q\in L^\infty$, all three hold (Theorem~\ref{thm:bounded});
\item for the logarithmic datum \eqref{eq:logdatum}, if (LF) holds then $\sum_{q\in\cR(I\times\T)}|\lambda_q|^2\ge c_{\rm LF}\,c\,s^8|I|\log^2(1/|I|)$ by Theorem~\ref{thm:sharp}; so (i)--(iii) fail, and then no far-field improvement can rescue the estimate: the failure is local, at the Whitney scale.
\end{itemize}
\end{corollary}
The second item is purely conditional on (LF) for that datum, which we have not verified.

\subsection{The remaining link: a characterization in terms of $(K,L)$}
Under (LF) the critical estimate becomes the statement that the measure $|C\mathcal Q|^2w_1w_2\,dV$ is a Carleson measure for open sets. The question is then which $(K,L)$ produce such a measure. Theorem~\ref{thm:bounded} gives a sufficient condition, and the proof of Theorem~\ref{thm:sharp} suggests it is the right one in the separated family:
\begin{openproblem}[Separated data]\label{op:sep}
Let $L=s\,(a(z_1)+b(z_2))$ with $a,b$ holomorphic, nonconstant, $\Re a,\Re b$ bounded and $s$ small. Is it true that $\cE_{C\mathcal Q}$ is an open-set Carleson measure with constant $\lesssim1$ if and only if $a,b\in H^\infty$ (equivalently $\mathcal Q_{\rm lead}=\frac{Bs}4(\cj a-\cj b)$ is bounded)? Sufficiency is Theorem~\ref{thm:bounded}. For necessity one would repeat Steps 1--5 of the proof of Theorem~\ref{thm:sharp} with $a$ in place of $i\log(1-z)$, which requires a quantitative lower bound $\int_{S(I)}|a|^2|a'|^2w_1\,dA\gg|I|$ whenever $a\in\BMOA\setminus H^\infty$ with $\Re a$ bounded; this is an interesting problem about Carleson measures of $|a|^2|a'|^2w_1\,dA$.
\end{openproblem}
\paragraph{Summary of the program.} Establishing (FF) with an explicit splitting (Open Problem~\ref{op:ff} below) would convert the open-set estimate into a purely local statement (Theorem~\ref{thm:reduction}); (LF) would convert it into a statement about the tent measure of $C\mathcal Q$ (Theorem~\ref{thm:LFchar}); and Open Problem~\ref{op:sep} is the step from the tent measure to a characterization in terms of $(K,L)$. Each step is stated here with its exact hypotheses, so the proved results above are what the conditional characterization would be built on.

\section{Open problems and the classical datum}\label{sec:open}

\begin{openproblem}[An explicit far-field splitting]\label{op:ff}
Construct, from the signed identities \eqref{eq:Rdiv}--\eqref{eq:CQab}, an explicit $\Omega$-adapted splitting $\lambda_q=\lambda_q^{\rm loc}+\lambda_q^{\rm far}$ for which the far-field decay (FF) of Hypothesis~\ref{hyp:FF} can be \emph{proved} for a class of data with unbounded $\mathcal Q$. The commutator $[P,\eta]$ of a one-variable Cauchy projection with a cutoff removes the singularity near the diagonal, but on far annuli each dyadic shell contributes $O(1)$ and the sum reproduces the $\BMOA$ logarithm; a summable gain needs an additional signed cancellation between the two coordinate directions.
\end{openproblem}
\begin{openproblem}[Whitney coherence and a packet lower bound]\label{op:LF}
Verify (LF) (Hypothesis~\ref{hyp:LF}) for the logarithmic datum, i.e.\ show that $C\mathcal Q$ has nearly constant phase and comparable modulus on Whitney boxes, with canonical packets. This would upgrade Theorem~\ref{thm:sharp} to the packet coefficients $\sum_{q\subset I\times\T}|\lambda_q|^2$.
\end{openproblem}
\begin{openproblem}[Sharp class]\label{op:sharp}
Characterize in terms of $(K,L)$ the data for which $\cE_{C\mathcal Q}$ is an open-set Carleson measure. Theorem~\ref{thm:bounded} shows $\mathcal Q\in L^\infty$ suffices; Theorem~\ref{thm:sharp} shows $\mathcal Q\sim\log$ fails. Is a scale-uniform control of the Whitney averages of $\mathcal Q$ also necessary? Open Problem~\ref{op:sep} is the separated case.
\end{openproblem}
\begin{openproblem}[What replaces $C\mathcal Q$ under the classical datum?]\label{op:replace}
For $|f_1|+|f_2|\ge\delta$ the primitive $u^{(1)}=\cj{f_2}/(f_1F)$ is unbounded near $\{f_1=0\}$. Determine which quantity built from the chart primitives and a partition of unity must satisfy a product-Carleson condition to produce a bounded solution. Is $C\mathcal Q$ the relevant object when $u$ cannot be taken bounded?
\end{openproblem}
\begin{openproblem}[Projective patching]\label{op:patching}
On $U_1=\{f_1\ne0\}$, $U_2=\{f_2\ne0\}$ there are local primitives $u^{(1)}=\cj{f_2}/(f_1F)$ and $u^{(2)}=-\cj{f_1}/(f_2F)$ with $\ddbar u^{(1)}=\ddbar u^{(2)}=\omega$, and on the overlap $u^{(1)}-u^{(2)}=(|f_2|^2+|f_1|^2)/(f_1f_2F)=1/(f_1f_2)$, a holomorphic cocycle compatible with the antisymmetric structure. Can the local primitives be glued with a phase-preserving open-set estimate when the cocycle itself is unbounded?
\end{openproblem}
These problems are the content of the program; none is solved here. We emphasize again that for the zero-free datum treated in this paper the corona problem is trivial (Proposition~\ref{prop:trivial}), so the results above are results about the primitive, the signed projection difference and the critical form, and not corona theorems.

\appendix
\section{A periodic weighted Journ\'e lemma}\label{app:journe}

\subsection{Motivation: why maximal rectangles cannot simply be summed}
On the bidisc the right Carleson conditions are tested on arbitrary open sets $\Omega\subset\T^2$, not only on rectangles. Given a coefficient sequence $(\lambda_q)$ one would like to bound $\sum_{q\in\cR(\Omega)}|\lambda_q|^2$ by $|\Omega|$ after having a \emph{rectangular} bound $\sum_{q\subset R}|\lambda_q|^2\lesssim|R|$. The natural idea is to group the rectangles in $\Omega$ under the maximal ones and sum the rectangular bounds. This fails, as the simplest open set shows.

\begin{example}[A strip]\label{ex:strip}
Let $\Omega=\T\times[0,\varepsilon)$ with $\varepsilon=2^{-m}$, so $|\Omega|=\varepsilon$. A rectangle $I\times J\in\cR(\Omega)$ is \emph{2-maximal} if $J^{(1)}$ (the parent of $J$) gives $I\times J^{(1)}\not\subset\Omega$. In the strip these are exactly the rectangles $I\times[0,\varepsilon)$, $I\in\cD$ arbitrary (any sub-interval $J\subsetneq[0,\varepsilon)$ has its parent inside $[0,\varepsilon)$, so is not maximal; and $[0,\varepsilon)^{(1)}=[0,2\varepsilon)\not\subset[0,\varepsilon)$). For each generation $n$ they tile the strip, so
\[
 \sum_{R\ \text{2-maximal}}|R|=\sum_{n\ge0}\varepsilon=\infty\quad\text{while}\quad |\Omega|=\varepsilon .
\]
Summing a rectangular bound over the maximal rectangles would therefore give $\infty\cdot|\Omega|$.
\end{example}
Journ\'e's insight \cite{Journe1986} is that this divergence is caused by rectangles that are \emph{deeply embedded} in the opposite coordinate: in the example, $I\times[0,\varepsilon)$ extends all the way to $\T\times[0,\varepsilon)\subset\Omega$ in the first coordinate, however small $I$ is. If a coefficient estimate carries a decaying factor $\omega(e_1)$ in the number of ancestors $e_1$ of the first coordinate that remain in (an enlargement of) $\Omega$, the divergence disappears: in the example $e_1(I\times[0,\varepsilon);\Omega)=\gen(I)$ and $\sum_n\omega(n)\,\varepsilon=\varepsilon\sum\omega<\infty$. The lemma below is the precise form of this: weighted sums over maximal rectangles are bounded by $|\Omega|$ times the sum of the weights. It is what converts a far-field estimate with embeddedness decay (Hypothesis~\ref{hyp:FF}) into an open-set square-sum estimate (Theorem~\ref{thm:reduction}).

\subsection{Definitions}
Let $\cD,\cR,\cR(\Omega)$ be as in Section~\ref{sec:positive}. For $I\in\cD_n$ write $\gen(I)=n$ and $I^{(k)}$ for its $k$th dyadic ancestor, $0\le k\le n$ (so $I^{(n)}=\T$ and no ancestor beyond $\T$ exists). The \emph{2-maximal rectangles} of $\Omega\subset\T^2$ are
\[
 \cM_2(\Omega)=\{I\times J\in\cR(\Omega):\ J=\T\ \text{or}\ I\times J^{(1)}\not\subset\Omega\}.
\]
The strong dyadic maximal function is $M^s g(x)=\sup_{R\in\cR,\,x\in R}|R|^{-1}\int_R|g|$, and for measurable $\Omega$
\[
 \begin{gathered}
 \widetilde\Omega=\{M^s\mathbf 1_\Omega>\tfrac12\},\\
 e_1(R;\Omega)=\max\{0\le k\le\gen(I):\ I^{(k)}\times J\subset\widetilde\Omega\}\quad(R=I\times J\in\cR(\Omega)).
 \end{gathered}
\]
The set over which the maximum is taken contains $k=0$: any $x\in R\subset\Omega$ has $M^s\mathbf 1_\Omega(x)\ge|R\cap\Omega|/|R|=1>\frac12$, so $R\subset\widetilde\Omega$. For open $\Omega$ every point lies in a dyadic rectangle contained in $\Omega$, so $\Omega\subset\widetilde\Omega$.

\begin{lemma}[Canonical packets]\label{lem:packets}
Let $\Omega\subset\T^2$ be arbitrary. For $q=I\times J\in\cR(\Omega)$ let $m(q)$ be the largest $m\ge0$ with $I\times J^{(m)}\subset\Omega$ (ancestors up to $\T$), $J^*_q=J^{(m(q))}$ and $\pi_2(q)=I\times J_q^*$. Then:
\begin{enumerate}[label=(\roman*)]
\item $\pi_2(q)\in\cM_2(\Omega)$;
\item the fibres $\cP(R)=\pi_2^{-1}(R)$, $R\in\cM_2(\Omega)$, partition $\cR(\Omega)$, and for $R=I_R\times J_R$ one has $\cP(R)=\{I_R\times J:\ J\in\cD,\ J\subset J_R\}$;
\item if $I_R^{(k)}\times J_R\subset\widetilde\Omega$ then $I_R^{(k)}\times J\subset\widetilde\Omega$ for all $I_R\times J\in\cP(R)$.
\end{enumerate}
\end{lemma}
\begin{proof}
The set $A_q=\{m:I\times J^{(m)}\subset\Omega\}$ contains $0$, is an initial segment (if $m\in A_q$ and $n\le m$ then $J^{(n)}\subset J^{(m)}$), and is finite because ancestors stop at $\T$; so $m(q)$ exists. If $J_q^*\ne\T$, maximality of $m(q)$ gives $I\times(J_q^*)^{(1)}\not\subset\Omega$, so $\pi_2(q)\in\cM_2(\Omega)$ (i). Each $q$ lies in exactly one fibre, so the fibres partition $\cR(\Omega)$. If $\pi_2(q)=R$ then $I_q=I_R$ and $J_q\subset J_R$. Conversely, for $J\subset J_R$ we have $I_R\times J\subset R\subset\Omega$, the chain of ancestors of $J$ is admissible through $J_R$, and not beyond since $R$ is 2-maximal; so $\pi_2(I_R\times J)=R$ (ii). (iii) follows from $I_R^{(k)}\times J\subset I_R^{(k)}\times J_R$.
\end{proof}
Thus a packet $\cP(R)$ is the column of all descendants of the top $R$ in the second coordinate with the first coordinate fixed, and every member inherits the first-coordinate embeddedness of its top.

\subsection{The lemma}
\begin{lemma}[Periodic weighted Journ\'e lemma]\label{lem:journe}
Let $\Omega\subset\T^2$ be measurable and $\omega:\mathbb N_0\to[0,\infty)$ non-increasing with $\sum_k\omega(k)<\infty$. Then
\[
 \sum_{R\in\cM_2(\Omega)}\omega\bigl(e_1(R;\Omega)\bigr)\,|R|\ \le\ 3\Bigl(\sum_{k=0}^\infty\omega(k)\Bigr)|\Omega| .
\]
The same holds with the coordinates interchanged.
\end{lemma}
\begin{proof}
Put $\delta(k)=\omega(k)-\omega(k+1)\ge0$. For $R=I\times J\in\cM_2(\Omega)$ write $e=e_1(R;\Omega)$ and $n=\gen(I)$, so $0\le e\le n$. \emph{Telescoping with a terminal term:}
\[
 \omega(e)=\sum_{k=e}^{n-1}\delta(k)+\omega(n).
\]
Multiplying by $|R|$, summing over $R$ and exchanging the order of summation,
\begin{equation}\label{eq:decomp}
 \sum_{R}\omega(e_1(R;\Omega))|R|=\sum_{k\ge0}\delta(k)\!\!\sum_{\substack{R\in\cM_2(\Omega)\\ e_1(R;\Omega)\le k<\gen(I_R)}}\!\!|R|\ +\ \sum_{n\ge0}\omega(n)\!\!\sum_{\substack{R\in\cM_2(\Omega)\\ \gen(I_R)=n}}\!\!|R| .
\end{equation}

\emph{Two facts about $2$-maximal rectangles.} Let $R=I\times J$ and $R'=I'\times J'$ be distinct elements of $\cM_2(\Omega)$ that intersect. Then $I,I'$ are nested and $J,J'$ are nested. (a) If $I=I'$, say $J\subsetneq J'$, then $J^{(1)}\subset J'$ and $I\times J^{(1)}\subset R'\subset\Omega$, contradicting the 2-maximality of $R$; so $I=I'$ forces $R=R'$. (b) Hence $I\ne I'$; say $I\subsetneq I'$. If $J\subsetneq J'$ the same argument contradicts the 2-maximality of $R$; so $J'\subseteq J$.

\emph{Second term of \eqref{eq:decomp}.} Two distinct intersecting rectangles with $\gen(I)=\gen(I')$ would have $I=I'$, contradicting (a). So the 2-maximal rectangles with $\gen(I)=n$ are pairwise disjoint subsets of $\Omega$, and the inner sum is $\le|\Omega|$. The second term is $\le|\Omega|\sum_n\omega(n)$.

\emph{First term.} Fix $k\ge0$ and $0\le i\le k$, and let $\cA(k,i)$ be the family of $R\in\cM_2(\Omega)$ with $e_1(R;\Omega)\le k<\gen(I_R)$ and $\gen(I_R)\equiv i\pmod{k+1}$. For $R\in\cA(k,i)$ the ancestor $I^{(k+1)}$ exists. If $R,R'\in\cA(k,i)$ are distinct and intersect, then by (a),(b) (after relabelling) $I\subsetneq I'$ and $J'\subseteq J$, and since the generations are congruent mod $(k+1)$, $\gen(I)-\gen(I')\ge k+1$, so $I'\supseteq I^{(k+1)}$. Define
\[
 E(R)=R\setminus\bigcup\{R'\in\cA(k,i):\ I'\supsetneq I\}.
\]
\emph{The sets $E(R)$ are pairwise disjoint:} if $R\ne R''$ are in $\cA(k,i)$ and intersect with $I\subsetneq I''$, then $E(R)\cap R''=\emptyset$ by definition, while $E(R'')\subset R''$.

\emph{$|E(R)|\ge\frac12|R|$:} the removed set is $I\times\bigcup J'$, the union over those $R'\in\cA(k,i)$ with $I'\supsetneq I$ that meet $R$ (each such $R'$ meets $R$ in $I\times J'$, $J'\subseteq J$). Suppose $|\bigcup J'|>\frac12|J|$. Every such $R'\subset\Omega$ contains $I^{(k+1)}\times J'$, so $|(I^{(k+1)}\times J)\cap\Omega|\ge|I^{(k+1)}|\,|\bigcup J'|>\frac12|I^{(k+1)}\times J|$. But $I^{(k+1)}\times J$ is a dyadic rectangle, so every point of it has $M^s\mathbf 1_\Omega>\frac12$, i.e.\ $I^{(k+1)}\times J\subset\widetilde\Omega$, whence $e_1(R;\Omega)\ge k+1$, a contradiction.

Hence $\sum_{R\in\cA(k,i)}|R|\le2\sum|E(R)|\le2|\Omega|$, and summing over $i=0,\dots,k$,
\[
 \sum_{\substack{R\in\cM_2(\Omega)\\ e_1\le k<\gen(I_R)}}|R|\le2(k+1)|\Omega| .
\]
The first term of \eqref{eq:decomp} is therefore at most $2|\Omega|\sum_{k\ge0}(k+1)\delta(k)$. Abel summation gives $\sum_{k=0}^{N}(k+1)\delta(k)=\sum_{k=0}^N\omega(k)-(N+1)\omega(N+1)$, and $(N+1)\omega(N+1)\to0$ because $\omega$ is non-increasing and summable; so $\sum_k(k+1)\delta(k)=\sum_k\omega(k)$. The first term is $\le2|\Omega|\sum\omega$, the second $\le|\Omega|\sum\omega$; the total is $3|\Omega|\sum\omega$.
\end{proof}

\begin{corollary}[Exponential weights]\label{cor:journe-exp}
For $\varepsilon>0$,
\[
 \sum_{R\in\cM_2(\Omega)}|R|\,2^{-\varepsilon e_1(R;\Omega)}\le\frac{3}{1-2^{-\varepsilon}}\,|\Omega| .
\]
\end{corollary}
\begin{proof}
Take $\omega(k)=2^{-\varepsilon k}$.
\end{proof}

\begin{remark}[Relation to the literature; what is and is not new]
Journ\'e's lemma in the form of weighted sums over maximal rectangles goes back to \cite{Journe1985,Journe1986,Pipher1986}; dyadic versions are in \cite{CabrelliLaceyMolterPipher2006} and, with the sharp constant $2$ for an unbounded product dyadic system and a general product measure, in \cite[Thm.~8.1]{HytMart2014}. The proof above follows the latter. The differences are the \emph{terminal} generation of the periodic tree (the root $\T$), which produces the extra term $\sum\omega(n)\,|\Omega|$ in \eqref{eq:decomp} and hence the constant $3$ (not optimized), and the fact that the lemma is stated for the periodic strong maximal function with explicit disjointness of the sets $E(R)$. The proof sums only over rectangles already contained in $\Omega$ and does not use dyadic accessibility, so $\Omega$ need only be measurable. Passing from the dyadic estimate to a grid-independent continuous product-$\BMO$ norm needs the usual shifted-grid argument, which is a separate step and is not carried out here.
\end{remark}

\section*{Declarations}
\begin{itemize}
\item During the preparation of this manuscript, the author used Claude (Anthropic) to assist in organizing and checking calculations and preparing the \LaTeX{} source. Following the use of this tool, the author reviewed and edited the content as necessary and takes full responsibility for the accuracy and integrity of the published work.

\item This research received no external funding.

\item The author declares no conflicts of interest.

\item This manuscript has not been published previously and is not currently under consideration for publication elsewhere.
\end{itemize}

\end{document}